\documentclass[11pt,reqno]{amsart}
\usepackage{mathrsfs}
\usepackage[breaklinks]{hyperref}
\usepackage[dvipsnames]{xcolor} 
\usepackage{diagbox}
\usepackage{latexsym}
\usepackage{upref, eucal}
\usepackage{tikz}
\usepackage{amsmath, amssymb, graphicx}
\usepackage{epsfig}
\usepackage{tkz-euclide}

\usepackage[headheight=110pt,top=1in, bottom=.9in, left=0.8in, right=0.8in]{geometry}
\allowdisplaybreaks
\usepackage{url}
\usepackage{amssymb}
\newcommand{\pFq}[5]{\ensuremath{{}_{#1}F_{#2} \left( \genfrac{}{}{0pt}{}{#3}
		{#4} \bigg| {#5} \right)}}

\newcommand{\Res}{\operatorname{Res}}

\renewcommand{\Im}{\operatorname{Im}}

\renewcommand{\a}{\alpha}
\renewcommand{\b}{\beta}
\newcommand{\e}{\epsilon}
\renewcommand{\d}{{\delta}}

\newcommand{\G}{\Gamma}

\newcommand{\z}{\zeta}

\renewcommand{\(}{\left\(}
\renewcommand{\)}{\right\)}
\renewcommand{\[}{\left\[}
\renewcommand{\]}{\right\]}

\numberwithin{equation}{section}
\theoremstyle{plain}
\newtheorem{theorem}{Theorem}[section]
\newtheorem{lemma}[theorem]{Lemma}
\newtheorem{corollary}[theorem]{Corollary}
\newtheorem{proposition}[theorem]{Proposition}

\newtheorem{remark}[]{Remark}

\makeatletter
\def\proof{\@ifnextchar[{\@oproof}{\@nproof}}
\def\@oproof[#1][#2]{\trivlist\item[\hskip\labelsep\textit{#2 Proof of\
		#1.}~]\ignorespaces}
\def\@nproof{\trivlist\item[\hskip\labelsep\textit{Proof.}~]\ignorespaces}

\makeatother

\makeatletter
\def\@tocline#1#2#3#4#5#6#7{\relax
	\ifnum #1>\c@tocdepth 
	\else
	\par \addpenalty\@secpenalty\addvspace{#2}%
	\begingroup \hyphenpenalty\@M
	\@ifempty{#4}{%
		\@tempdima\csname r@tocindent\number#1\endcsname\relax
	}{%
		\@tempdima#4\relax
	}%
	\parindent\z@ \leftskip#3\relax \advance\leftskip\@tempdima\relax
	\rightskip\@pnumwidth plus4em \parfillskip-\@pnumwidth
	#5\leavevmode\hskip-\@tempdima
	\ifcase #1
	\or\or \hskip 1em \or \hskip 2em \else \hskip 3em \fi%
	#6\nobreak\relax
	\dotfill\hbox to\@pnumwidth{\@tocpagenum{#7}}\par
	\nobreak
	\endgroup
	\fi}
\makeatother

\allowdisplaybreaks

\begin{document}
	\title[An inversion formula for the Lambert series of $\log^k(n)$]{An inversion formula for the Lambert series of $\log^k(n)$, a mean-value theorem, and the Mittag-Leffler function $E_{2,b}(z)$}
	\author{Shashank Chorge, Atul Dixit and Gaurav Kumar}
	\address{Department of Mathematics, Indian Institute of Technology Gandhinagar, Palaj, Gandhinagar 382355, Gujarat, India} 
	\email{shashankashok.c@iitgn.ac.in; adixit@iitgn.ac.in; kumargaurav@iitgn.ac.in}
	\begin{abstract}
	A non-modular inversion formula for the Lambert series $\sum\limits_{n=1}^{\infty}\displaystyle\frac{\log^k(n)}{e^{ny}-1}$ is derived for any $k\in\mathbb{N}\cup\{0\}$. It transforms the sum into an infinite series involving generalized digamma functions $\psi_j(w)$. An asymptotic expansion of the Lambert series as $y\to0$ is obtained  as an application of this result, which, in turn, is used to derive the asymptotic estimate of the integral $	\int_{0}^{\infty}\zeta^{(m)}\left(\frac{1}{2}-it\right)\zeta^{(k)}\left(\frac{1}{2}+it\right)e^{-\delta t}\, dt$ as $\delta\to0$. An explicit formula for the Taylor coefficients of the Mittag-Leffler function $E_{2,b}(z)$, expanded in power series around $b=1$, is found for the first time. A unifying thread in all of these endeavors is the integral $\displaystyle\int_{0}^{\infty}\frac{t\cos(xt)\log^{k}(t)}{t^2+w^2}\, dt$, which is the continuous analogue of the series considered by Landau and Deninger in their studies on the evaluation of $L'(1, \chi)$, where $L(s, \chi)$ is the rational $L$-function associated to an even Dirichlet character $\chi$. Several supplementary results, which are interesting in their own right, are established along the way.
	\end{abstract}
	\maketitle
	\tableofcontents
	\section{Introduction and main results}\label{intro}

Let $L(s, \chi)$ denote the rational $L$-function associated to an odd Dirichlet character $\chi$. It is well-known, due to Berger \cite{berger} and Lerch \cite{lerch}, that the quantity $L'(1, \chi)$ is expressible as a linear combination of $\log\Gamma$ function at rational points, thanks to Kummer's formula
\begin{align*}
\sum_{n=1}^{\infty}\frac{\sin(2\pi nx)\log(n)}{n}=\pi\left[\log(\Gamma(x))+\frac{1}{2}\log\left(\frac{\sin(\pi x)}{\pi}\right)+\left(x-\frac{1}{2}\right)(\gamma+\log(2\pi))\right],
\end{align*}	
valid for $0<x<1$. Here $\gamma$ denotes Euler's constant. The corresponding problem for an even character $\chi$ entails the study of the series $\displaystyle\sum_{n=1}^{\infty}\frac{\cos(2\pi nx)\log(n)}{n}$, for which a Kummer-type formula is not known, and which, therefore, needs a completely different treatment; see, for example, Deninger \cite{deninger} and Landau \cite{landau}. The Theory of Special Functions is replete with examples of such functions which may look like companions of each other but exhibit contrasting behavior. 
	 
	The analogous problem for the continuous analogues of these series reveals even starker behavior in that while we have \cite[p.~536, Formula \textbf{2.6.32.3}]{prudnikov1}, for $x>0$, 
	\begin{align*}
	\int_{0}^{\infty}\frac{\sin(xt)\log(t)}{t}\, dt=-\frac{\pi}{2}(\gamma+\log(x)),
	\end{align*}
	the companion integral $	\displaystyle\int_{0}^{\infty}\frac{\cos(xt)\log(t)}{t}\, dt$ does not even converge! The obvious rectification of this integral to have convergence is $\displaystyle\int_{0}^{\infty}\frac{t\cos(xt)\log(t)}{t^2+w^2}\, dt$, where Re$(w)>0$, and its natural generalization is $\displaystyle\int_{0}^{\infty}\frac{t\cos(xt)\log^k(t)}{t^2+w^2}\, dt$, where $k\in\mathbb{N}\cup\{0\}$. These integrals are not easy to deal with; nevertheless, as will be shown in this paper, these integrals occur in quite disparate areas - analytic number theory with applications to the  moments of the derivatives of the Riemann zeta function, coefficients of the Mittag-Leffler function which is instrumental in fractional calculus. See Theorems \ref{psml}, \ref{GenMonthlyProb} and \ref{Gen3.4}.

	In 2021, the second author \cite{dixit amm1} posed a problem in the \emph{Problems and Solutions} section of the American Mathematical Monthly. It asked to prove that for $u>0$,
	\begin{equation}\label{interchange not allowed}
	\sum_{m=1}^{\infty}\int_{0}^{\infty}\frac{t\cos(t)}{t^2+m^2u^2}\, dt=\int_{0}^{\infty}\left(\sum_{m=1}^{\infty}\frac{t\cos(t)}{t^2+m^2u^2}-\frac{\pi}{2u}\cos(t)\right)\, dt,
	\end{equation}
	thereby re-emphasizing the need to check the permissibility of the   interchange of the order of summation and integration. 
	The proposer's solution to the above problem consisted of combining the recent closed-form evaluation derived by him with Gupta, Kumar and Maji \cite[Theorem 2.2]{DGKM}, namely,
	\begin{equation}\label{raabesumeqn}
		\sum_{m=1}^{\infty}\int_{0}^{\infty}\frac{t\cos(t)}{t^2+m^2u^2}\, dt=\frac{1}{2}\left\{\log\left(\frac{u}{2\pi}\right)-\frac{1}{2}\left(\psi\left(\frac{iu}{2\pi}\right)+\psi\left(\frac{-iu}{2\pi}\right)\right)\right\},
	\end{equation}
	(valid actually for Re$(u)>0$), where $\psi(w)$ denotes the logarithmic derivative of the Gamma function $\Gamma(w)$, with Wigert's integral evaluation \cite[Equation (3)]{wig0} 
	\begin{align*}
	\int_{0}^{\infty}\left(\frac{1}{e^t-1}-\frac{1}{t}\right)\cos(at)\, dt=\log(a)-\frac{1}{2}\left(\psi(ia)+\psi(-ia)\right),
	\end{align*}
	valid for $a>0$. One of the intermediate goals of this paper is to generalize \eqref{interchange not allowed} since the generalization is imperative in deriving the main theorem of this paper. See Theorem \ref{GenMonthlyProb}.
	
	 The identity in \eqref{raabesumeqn}, which is used in deriving \eqref{interchange not allowed}, also has several applications in that it is used to derive modular as well as non-modular inversion formulas for generalized Lambert series or their analogues. See \cite{hhf1}, \cite{DGKM} and \cite{AK}. In this paper, among other things, we obtain a generalization of \eqref{raabesumeqn} (see Theorem \ref{Gen3.4} below), which will be instrumental in obtaining the main result of this paper, namely, Theorem \ref{lamb_logk}.
	 
An example of a non-modular inversion formula is  \cite[Theorem 2.4]{dkk}
	 	\begin{align}\label{moved to the introduction}
	 	&\sum_{n=1}^\infty  \sigma_a(n)e^{-ny}+\frac{1}{2}\left(\left(\frac{2\pi}{y}\right)^{1+a}\mathrm{cosec}\left(\frac{\pi a}{2}\right)+1\right)\zeta(-a)-\frac{1}{y}\zeta(1-a)\nonumber\\
	 	&=\frac{2\pi}{y\sin\left(\frac{\pi a}{2}\right)}\sum_{n=1}^\infty \sigma_{a}(n)\Bigg(\frac{(2\pi n)^{-a}}{\Gamma(1-a)} {}_1F_2\left(1;\frac{1-a}{2},1-\frac{a}{2};\frac{4\pi^4n^2}{y^2} \right) -\left(\frac{2\pi}{y}\right)^{a}\cosh\left(\frac{4\pi^2n}{y}\right)\Bigg),
	 \end{align}
 which is valid for $\textup{Re}(y)>0$ and any complex $a$ such that $\textup{Re}(a)>-1$. Here, ${}_1F_{2}(a;b, c;z)$ is the generalized hypergeometric function
 \begin{equation*}
 	{}_1F_2(a;b, c; z):=\sum_{n=0}^{\infty}\frac{(a)_n}{(b)_n(c)_n}\frac{z^n}{n!},
 \end{equation*}
 where $z\in\mathbb{C}$, $\zeta(s)$ is the Riemann zeta function, and
 \begin{align}\label{rising} (a)_n:=a(a+1)\cdots(a+n-1)
 \end{align}	
  is the shifted/rising factorial.

As shown in \cite[Theorem 2.5]{dkk}, the analytic continuation of \eqref{moved to the introduction} to the extended region Re$(a)>-2r-3, r\in\mathbb{N}\cup\{0\},$ contains many well-known and new transformation formulas as its special cases, for example, the transformation formula for the Dedekind eta function and Ramanujan's formula for odd zeta values. For Re$(\a), \textup{Re}(\b)>0$ with $\a\b=\pi^2$ and a  non-zero integer $r$, the latter is given by 
\begin{align}\label{zetaodd}
	\a^{-r}\left\{\frac{1}{2}\zeta(2r+1)+\sum_{n=1}^{\infty}\frac{n^{-2r-1}}{e^{2\a n}-1}\right\}&=(-\b)^{-r}\left\{\frac{1}{2}\zeta(2r+1)+\sum_{n=1}^{\infty}\frac{n^{-2r-1}}{e^{2\b n}-1}\right\}\nonumber\\
	&\quad-2^{2r}\sum_{j=0}^{r+1}\frac{(-1)^jB_{2j}B_{2r+2-2j}}{(2j)!(2r+2-2j)!}\a^{r+1-j}\b^j,
\end{align}
where $B_j$ denotes the $j^{\textup{th}}$ Bernoulli number. The above formula appears at several places in Ramanujan's work \cite[p.~319--320, formula (28)]{lnb},  \cite[p.~173, Ch. 14, Entry 21(i)]{ramnote}. See also \cite[p.~275-276]{bcbramsecnote}.	It is well-known that Ramanujan's formula not only encodes the modular inversion property of the Eisenstein series $E_{2k}(\tau)$, for $k>1,$ on $\textup{SL}_2\left(\mathbb{Z}\right)$ but also the inversion property of the quasi-modular form $E_2(\tau)$. The reader is referred to \cite{berndtstraubzeta} and \cite{dixit em} for details.
		
Besides encapsulating several formulas in one sweep, another advantage of \eqref{moved to the introduction} lies in the fact that the presence of the continuous variable $a$ allows for differentiation with respect to $a$, and this has a meaningful outcome. (Compare this with the fact that differentiation of a modular form (with respect to $\tau$, or equivalently, with respect to $\alpha$ in the case of \eqref{zetaodd} with $r<-1$) does not preserve modularity and hence one has to resort to the so-called \emph{Serre derivative} \cite[p.~48]{1-2-3}.) 

Indeed, if we differentiate \eqref{moved to the introduction}, say, $k$ times  \emph{with respect to $a$}, and then let $a\to0$, we get an explicit non-modular inversion formula, which is the main result of our paper. To state it, however, we first need to define several objects.

For Re$(s)>1$ and $w\in\mathbb{C}\backslash(\mathbb{R}^{-}\cup\{0\})$, the Hurwitz zeta function is defined by \cite[p.~251]{Apostol}
\begin{align}\label{HZetaDef}
	\zeta(s,w)=\sum_{n=0}^{\infty}\frac{1}{(n+w)^s}.
\end{align}
It is a well-known fact \cite[p.~255, Theorem 12.4]{Apostol} that $\zeta(s, w)$ can be analytically continued to the entire complex plane except for a simple pole at $s=1$ with residue $1$. The Laurent series expansion of  $\zeta(s, w)$ is given by
\begin{equation}\label{hurwitzlaurent}
	\zeta(s, w)=\frac{1}{s-1}+\sum_{\ell=0}^{\infty}\frac{(-1)^\ell\gamma_\ell(w)}{\ell!}(s-1)^\ell,
\end{equation}
where\footnote{Berndt \cite{berndthurwitzzeta} has the factor $\frac{(-1)^{\ell}}{\ell!}$ in the definition of $\gamma_\ell(w)$ instead of the summand in \eqref{hurwitzlaurent}.}
\begin{equation}\label{scz}
	\gamma_\ell(w):=\lim_{n\to\infty}\left(\sum_{j=0}^{n}\frac{\log^{\ell}(j+w)}{j+w}-\frac{\log^{\ell+1}(n+w)}{\ell+1}\right),
\end{equation}
so that $\gamma_\ell(1)=\gamma_\ell$, \emph{the Stieltjes constants}. 

Next, let $\mathbb{D}:=\mathbb{C}\backslash\{x\in\mathbb{R}|\  x\leq0\}$. Dilcher \cite{dilcher}  defined the generalized digamma function $\psi_\ell(w)$ as the logarithmic derivative of his Gamma function $\Gamma_\ell(w)$. Also, from \cite[Proposition 10]{dilcher}, for $w\in\mathbb{D}$, we have
\begin{equation}\label{psikz}
	\psi_\ell(w)=-\gamma_\ell-\frac{\log^{\ell}(w)}{w}-\sum_{n=1}^{\infty}\left(\frac{\log^{\ell}(n+w)}{n+w}-\frac{\log^{\ell}(n)}{n}\right),
\end{equation}
 where $\ell\in\mathbb{N}\cup\{0\}$. Entry 22 of Chapter 8 in Ramanujan's second notebook  \cite{RN_1} already involves this function $\psi_\ell(w)$. Deninger  \cite[p.~173]{deninger} considered the function
 \begin{equation*}
 	R_\ell(w):=(-1)^{\ell+1}\left(\frac{\partial^{\ell}}{\partial s^\ell}\zeta(0, w)-\zeta^{(\ell)}(0)\right)
 \end{equation*}
with $R_\ell(1)=0$. He studied $R_2(w)$ in detail and showed that its properties lead to a better understanding of the Kronecker limit formulas for the zeta functions of abelian extensions of $\mathbb{Q}$.	 

Ishibashi and Kanemitsu \cite[p.~78]{ishikan} showed that
\begin{equation}\label{psir}
	\psi_\ell(w)=\frac{1}{\ell+1}R_{\ell+1}'(w)
\end{equation}
whereas Shirasaka \cite[p.~136]{shirasaka} proved that
\begin{equation}\label{shirasaka result}
\psi_\ell(w)=-\gamma_\ell(w),	
\end{equation} 
so that for $\ell\geq0$, $\psi_\ell(w)$ is just the additive inverse of the $\ell^{\textup{th}}$ Laurent series coefficient of the Hurwitz zeta function.

 There are several studies related to $\psi_\ell(w)$. For example, for $\ell\geq1$ and $x\in\mathbb{D}$, using \eqref{psir}, we see that Ishibashi's $\ell$-th order Herglotz function given by \cite[Equation (2.12)]{ishibashi}
 	\begin{equation*}
 	\Phi_\ell(x):=\sum_{n=1}^{\infty}\frac{\ell\psi_{\ell-1}(nx)-\log^{\ell}(nx)}{n}
 \end{equation*}
makes its appearance in the evaluation of the Laurent coefficients of the zeta function $Z_{Q_k}(s)$ associated to the indefinite quadratic forms $Q_k$, with the $\ell=1$ case studied, first, by Zagier \cite{zagier1975}. These functions themselves satisfy nice functional equations \cite[Theorem 3.4]{dss2}. Languasco and Righi \cite{languasco} used the properties of $\exp{(R_2(x))}$ to investigate the Euler-Kronecker constants. The second author,  Sathyanarayana and Sharan \cite{dss} obtained a generalization of a famous result on page $220$ of Ramanujan's Lost Notebook involving a modified Herglotz function in the setting of $\psi_\ell(w)$. They also extended Guinand's modular relations for the higher derivatives of $\psi(x)$ to those for the higher derivatives of $\psi_\ell(x)$ for $\ell\geq0$. 

We are now ready to state the main result of our paper involving an infinite series consisting of $\psi_\ell(w)$, and which can be conceived as an inversion property of the Lambert series of $\log^k(n)$, that is, of $\sum\limits_{n=1}^{\infty}\displaystyle\frac{\log^k(n)q^n}{1-q^n}$, where $q=e^{-y}$, Re$(y)>0$.
\begin{theorem}\label{lamb_logk}
	For $\textup{Re}(y)>0$ and $k\in\mathbb{N}\cup\{0\}$, we have
	\begin{align}\label{lamb_logk_eqn}
		\sum_{n=1}^{\infty}\frac{\log^k(n)}{e^{ny}-1} = &k!\left\{\frac{\gamma_k}{k!y}+\sum_{\ell=-1}^{k}\frac{c_{\ell}}{(k-\ell)!}\left(\frac{1}{y}\log^{k-\ell}\left(\frac{1}{y}\right)-\frac{1}{2\pi}\Im(z_0^{k-\ell})\right)\right\}\nonumber\\&+\frac{1}{y}\sum_{n=0}^{k} \binom{k}{n} \log^{k-n}\left(\frac{1}{y}\right) \sum_{j=0}^{n} (-1)^{j-1}b_{n+1, j} \sum_{m=1}^{\infty} \mathscr{B}_j\left(\frac{2\pi m}{y}\right),
	\end{align}
	where, 
	\begin{equation}\label{z}
	z_0=-\log(2\pi)-i\pi/2,
	\end{equation}
	and for $k\in\mathbb{N}$ and $j\in\mathbb{N}\cup\{0\}$ such that $k-j\geq1$, $b_{k,j}$ are defined by
	\begin{align}\label{bkj}
		b_{k,j} := \binom{k-1}{j}\lim_{z\to1}\frac{d^{k-j-1}}{dz^{k-j-1}}\Gamma(z) = \binom{k-1}{j}\Gamma^{(k-j-1)}(1),
	\end{align}
the function $\mathscr{B}_j(w)$ is defined for \textup{Re}$(w)>0$ by 
	\begin{align}\label{Bjw}
		\mathscr{B}_j(w) := \psi_{j}(iw)+\psi_{j}(-iw)-\frac{\log^{j+1}(iw)}{j+1}-\frac{\log^{j+1}(-iw)}{j+1}+\frac{\log^{j}(iw)}{2iw}-\frac{\log^{j}(-iw)}{2iw},
	\end{align}
 and $c_{\ell}$ are the Arakawa-Kaneko constants  \cite[Corollary 5]{arakawa-kaneko} defined for $\ell\geq0$ by 
	\begin{align}\label{cNDef}
		c_{\ell} := \frac{1}{\ell!}\int_{0}^{\infty}\left(\log^{\ell}(t)-\log^{\ell}\left(\frac{t}{1-e^{-t}}\right)\right)\left(\frac{1}{e^t-1}-\frac{1}{t}\right)\, dt,\hspace{8mm} c_{-1}=1.
	\end{align}
\end{theorem}
The special case $k=0$ of the above theorem is Wigert's well-known result \cite[p.~203, Equation (A)]{wig0}
\begin{align*}
	\sum_{n=1}^{\infty}\frac{1}{e^{ny}-1}-\frac{1}{4}-\frac{\left(\gamma-\log(y)\right)}{y}=\frac{2}{y}\sum_{n=1}^{\infty}\left\{\log\left(\frac{2\pi n}{y}\right)-\frac{1}{2}\left(\psi\left(\frac{2\pi in}{y}\right)+\psi\left(-\frac{2\pi in}{y}\right)\right)\right\},
	\end{align*}
	which he termed \emph{`la formule importante'}, whereas the
$k=1$ case was obtained in \cite[Theorem 1.1]{bdg_log}.
 
Equation \ref{lamb_logk_eqn} is an inversion formula since its left-hand side containing the variable $y$ transforms into an expression involving $1/y$ on the right-hand side. It has a nice application in that it can be used to obtain the asymptotic expansion of all orders of the smoothly weighted moments of the derivatives of the Riemann zeta function which will be discussed soon. But we emphasize that it is only a \emph{by-product} of Theorem \ref{lamb_logk} when we let $y\to0$, and that the theorem itself is much stronger than that since it is valid for \emph{any} $y$ such that Re$(y)>0$.

The asymptotic behavior of the Lambert series of $\log^k(n)$ as $y\to0$ is now stated as an application of Theorem \ref{lamb_logk}. Its $k=1$ case was derived in \cite[Theorem 1.2]{bdg_log}.

	\begin{theorem}\label{lamb_logk_asymp thm}
	Let $\textup{Re}(y)>0$ and $k\in\mathbb{N}\cup\{0\}$. Let $z_0$ and $c_\ell$ be defined in \eqref{z} and \eqref{cNDef} respectively. As $y\to0$, 
	\begin{align}\label{lamb_logk_asymp}
		\sum_{n=1}^{\infty}\frac{\log^k(n)}{e^{ny}-1} &\sim k!\left\{\frac{\gamma_k}{k!y}+\sum_{\ell=-1}^{k}\frac{c_{\ell}}{(k-\ell)!}\left(\frac{1}{y}\log^{k-\ell}\left(\frac{1}{y}\right)-\frac{1}{2\pi}\Im(z_0^{k-\ell})\right)\right\}\nonumber\\
		&\quad+(-1)^k\sum_{\ell=1}^{\infty}\frac{B_{2\ell}}{(2\ell)!} \zeta^{(k)}(1-2\ell)y^{2\ell-1}.
	\end{align}
\end{theorem}

Let $M_{k}(T):=\int_{0}^{T}\left|\zeta\left(\frac{1}{2}+it\right)\right|^{2k}\, dt$ denote the $2k$-th moment of the Riemann zeta function on the critical line. Obtaining an asymptotic formula for $M_{k}(T)$ as $T\to\infty$ is a central problem in analytic number theory because, for example, if it is true that $M_k(T)=O_{k,\epsilon}(T^{1+\epsilon})$ for every natural number $k$, then the Lindel\"{o}f hypothesis follows \cite{soundararajan} (see also \cite{harlit}).

For $k=1$ and $k=2$, it has been proved, respectively, by Hardy and Littlewood \cite{hl} and by Ingham \cite{ingham0} (see also \cite{ingham}) that $M_1(T)\sim  T\log(T)$ and $M_2(T)\sim \frac{1}{2\pi^2} T\log^{4}(T)$ as $T\to\infty$. However, for $k>2$, no asymptotic formula is known although it is conjectured that $M_{k}(T)\sim C_k T\log^{k^2}(T)$ as $T\to\infty$, where $C_k$ are certain positive constants. We refer to an excellent survey article by Ivi\'{c} \cite{ivic} on the topic.
	
A related quantity for which obtaining mean-value theorems also occupies a premier position in the zeta-function theory is 
	$\int_{0}^{\infty}\left|\zeta\left(\frac{1}{2}+it\right)\right|^{2k}e^{-\delta t}\, dt$,
where, now, we are interested in its asymptotics as $\d\to0$. The two moments are related since a result in \cite[p.~159]{titch} states that if  $f(t)\geq0$ for all $t$ and if, for a given positive $m$, we have
\begin{equation}\label{p1}
	\int_{0}^{\infty}f(t)e^{-\delta t}\, dt\sim\frac{1}{\delta}\log^{m}\left(\frac{1}{\delta}\right)
\end{equation}
as $\delta\to0$, then it implies that as $T\to\infty$,
\begin{equation}\label{p2}
	\int_{0}^{T}f(t)\, dt\sim T\log^{m}(T).
\end{equation}
Our next result is an application of Theorem \ref{lamb_logk_asymp thm}, and gives the asymptotic expansion to all orders of the smoothly weighted moment for the product $\zeta\left(\frac{1}{2}-it\right)\zeta^{(k)}\left(\frac{1}{2}+it\right)$ for any non-negative integer $k$. Its special case $k=1$ was earlier obtained in \cite{bdg_log}.
	\begin{theorem}\label{kmoments}
		For $k\in\mathbb{N}\cup\{0\}$, as $\delta\to0$, $0<\textup{Re}(\delta)<\pi$,
		\begin{align}\label{kmoments_eqn}
			\int_{0}^{\infty}\zeta\left(\frac{1}{2}-it\right)\zeta^{(k)}\left(\frac{1}{2}+it\right)e^{-\delta t}\, dt
			&= \frac{(-1)^k}{\delta(k+1)}\log^{k+1}\left(\frac{1}{\delta}\right) +\sum_{\mu=0}^{2m-1}\sum_{j=0}^{k}\kappa_{\mu,j,k}\log^j(\delta)\delta^{\mu-1}\nonumber\\
			&\quad+O\left(\delta^{2m-1}\log^k(\delta)\right),
		\end{align}
		where $\kappa_{\mu,j,k}$ are certain constants. 
	\end{theorem}
	As a corollary, we obtain the asymptotic expansion of the smoothly weighted moment of $\zeta^{(m)}\left(\frac{1}{2}-it\right)\zeta^{(k)}\left(\frac{1}{2}+it\right)$ to all orders. Taking the leading term of this result and then employing the principle in \eqref{p1} and \eqref{p2} recovers a result of Gonek \cite{gonek}.
	\begin{corollary}\label{mkmoments}
		For $m,k\in\mathbb{N}\cup\{0\}$, as $\delta\to0$, $0<\textup{Re}(\delta)<\pi$,
		\begin{align*}
			\int_{0}^{\infty}\zeta^{(m)}\left(\frac{1}{2}-it\right)\zeta^{(k)}\left(\frac{1}{2}+it\right)e^{-\delta t}\, dt
			&= \frac{(-1)^{m+k}}{\delta(m+k+1)}\log^{m+k+1}\left(\frac{1}{\delta}\right) +\sum_{\mu=0}^{2n-1}\sum_{j=0}^{m+k}a_{\mu,j}\log^j(\delta)\delta^{\mu-1}\nonumber\\
			&\quad+O\left(\delta^{2n-1}\log^{m+k}(\delta)\right),
		\end{align*}
		where $a_{\mu,j}$ are certain constants. 
	\end{corollary}
	
	The two-variable Mittag-Leffler function $E_{a, b}(z)$, introduced by Wiman \cite{wiman}, is defined by
	\begin{align}\label{2varmldef}
		E_{a, b}(z):=\sum_{k=0}^{\infty}\frac{z^k}{\G(a k+b)}\hspace{10mm}(\textup{Re}(a)>0, \textup{Re}(b)>0).
	\end{align}
It is well-known \cite[p.~55]{gkmr} that $E_{a, b}(z)$ is entire function of $z$ for any $a$ with Re$(a)>0$ and any $b\in\mathbb{C}$. Also, it has been established \cite[Proposition 2.2]{rogosin} that $E_{a,b}(z)$ is an entire function in the variable $b$ for any $a$ with Re$(a)>0$ and any $z\in\mathbb{C}$. However, an exact formula for the coefficients of $E_{a,b}(z)$, expanded as a power series in $b$, has remained elusive, that is, to the best of our knowledge, it is not available in the literature; see \cite{brychkov russian}, for example. 

In the following theorem, we find an explicit formula for the coefficients of $E_{2,b}(z)$ around $b=1$. It is pleasing to note that the integral $\displaystyle\int_{0}^{\infty}\frac{u \cos(u)\log^{k}(u)}{u^2 +z}\, du$, where $k\in\mathbb{N}\cup\{0\}$, makes its appearance in this result as well! 
	\begin{theorem}\label{psml}
		Let $z>0$ and let $E_{2,b}(z)$ be defined in \eqref{2varmldef}. Then,
		\begin{align*}
			E_{2,b}(z)=\sum_{n=0}^{\infty}\frac{a_n(z)}{n!}(b-1)^n,
		\end{align*}
		where $a_n(z)$ is given by 
		\begin{align}\label{MG_der_eqn1}
		a_n(z)=\cosh(\sqrt{z})\left(\frac{-\log(z)}{2}\right)^n + (-1)^n \sum_{k=0}^{n}\binom{n}{k}\left(\frac{\pi}{2}\right)^{n-k-1} \sin\left(\frac{(n-k)\pi}{2}\right)\int_{0}^{\infty}\frac{u \cos(u)\log^{k}(u)}{u^2 +z}\, du.
		\end{align}
	\end{theorem}
	To prove this result, we need to find an exact formula for the successive derivatives of $E_{2,b}(z)$ with respect to the parameter $b$. This is derived in Theorem \ref{MG_der}. It is interesting to note that such a formula exists in light of the fact that finding exact formulas for derivatives of special functions with respect to their parameters hasn't always been an easy task \cite{marichev-brychkov}.
	
	This paper is organized as follows. In Section \ref{prelim}, we collect the results needed in the sequel. The setup for deriving Theorem \ref{lamb_logk} is made in Section \ref{setup}. Theorem \ref{GenMonthlyProb} of this section generalizes the Monthly problem in \eqref{interchange not allowed} and is used to prove the closed-form evaluation in Theorem \ref{Gen3.4} which, in turn, is the main ingredient in the proof of Theorem \ref{lamb_logk}. The latter itself is proved in Section \ref{inversion formula}. Section \ref{supplementary} is reserved for some interesting results such as the ``inversion'' of Theorem \ref{Gen3.4} using Ishibashi polynomials and an amusing identity which stresses the need to check the interchange operations with limits, derivatives, integration and summation. Section \ref{proof asymptotic} is reserved for the proof of the asymptotic expansion in Theorem \ref{lamb_logk_asymp thm}. Section \ref{results on moments} is devoted to establishing Theorem \ref{kmoments} and Corollary \ref{mkmoments}. In Section \ref{kf}, we show that the generalized digamma function is essentially the inverse Mellin transform of a function involving K\"{o}lbig's function $G_{\ell}(w,s)$ which satisfies a differential-difference equation.  Section \ref{taylor} contains for the first time an explicit formula for the Taylor coefficients of the Mittag-Leffler function $E_{2,b}(z)$ expanded around $b=1$ and a closed-form evaluation of a certain series involving the $n^{\textup{th}}$ of the Mittag-Leffler function with respect to $b$. We conclude the paper with two problems for future work discussed in Section \ref{cr}.
	
	\section{Preliminaries}\label{prelim}

		Stirling's formula in the vertical strip $\alpha\leq\sigma\leq\beta$ states that \cite[p.~224]{cop}
	\begin{equation}\label{strivert}
		|\Gamma(\sigma+it)|=(2\pi)^{\tfrac{1}{2}}|t|^{\sigma-\tfrac{1}{2}}e^{-\tfrac{1}{2}\pi |t|}\left(1+O\left(\frac{1}{|t|}\right)\right)
	\end{equation}
	uniformly as $|t|\to\infty$.
	For $-2<\textup{Re}(a)<1$ and  $\textup{Re}(w)>0$, we have \cite[p.~394, Formula \textbf{2.5.9.2}]{prudnikov1} 
	\begin{align}\label{cos wala}
		\int_{0}^{\infty} \frac{t^{1+a}\cos(t)}{t^2+w^2}\, dt = \frac{1}{2\sin(\pi a/2)}\left\{-\pi w^a \cosh(w)+\Gamma(a) {}_1F_{2}\left(1;\frac{1-a}{2},1-\frac{a}{2};\frac{w^2}{4}\right)\sin(\pi a) \right\}.
	\end{align}
	

We need the following useful result \cite[p.~260]{rogers}.
	\begin{theorem}\label{duis}
		Let $\frac{\partial}{\partial u}h(x,u)$ and $h(x, u)$ are continuous on $[c, \infty)\times[m, n]$, if $\int_{c}^{\infty}h(x, u)\, dx$ converges for at least one $u_0$ in $[m, n]$, and if $\int_{c}^{\infty}\frac{\partial}{\partial u}h(x, u)\, dx$ converges uniformly on $[m, n]$, then $\int_{c}^{\infty}h(x, u)\, dx$ converges uniformly on $[m, n]$, and 
		\begin{equation*}
			\frac{d}{du}\int_{c}^{\infty}h(x, u)\, dx=\int_{c}^{\infty}\frac{\partial}{\partial u}h(x, u)\, dx.
		\end{equation*}
	\end{theorem}
	Another result that will be required is Parseval's formula \cite[p.~83, Equation (3.1.13)]{kp}\label{Parseval}:
	\begin{theorem}
		Suppose $F(s)$ and $G(s)$ respectively denote the Mellin transforms of $f(x)$ and $g(x)$. If $F(1-s)$ and $G(s)$ have a common strip of analyticity, then for any vertical line $Re(s)=c$ in the common strip,
		\begin{align}\label{Parseval1}
			\frac{1}{2 \pi i} \int_{(c)} F(1-s)G(s) ds = \int_{0}^\infty f(t) g(t) dt,
		\end{align}
		withthe assumption that the integral on the right-hand side exists and the conditions 
		\begin{equation*}
			t^{c-1} g(t) \in L[0, \infty)\hspace{5mm}\text{and}\hspace{5mm}F(1-c-it) \in L(-\infty,  \infty)
		\end{equation*}
		hold. 
	\end{theorem}

\section{An inversion formula for the Lambert series of $\log^k(n)$: The setup }\label{setup}
Here we will collect several results which will be used in the proof of Theorem \ref{lamb_logk}.
	\begin{theorem}\label{sumHZeta}
	For $\textup{Re}(z)>0$ and $0<w<1$,
	\begin{align}\label{sumHZeta_eqn}
		&\frac{
		\Gamma(2 z+1)}{2}\left(\zeta(2z+1,iw)+\zeta(2z+1,-iw)-\frac{\cos(\pi z)}{z w^{2z}}\right) \nonumber\\
	&= \int_{0}^{\infty}t^{2z}\left(\frac{1}{e^t-1}-\frac{1}{t}\right) \cos(wt)\, dt -\Gamma(2 z+1)\frac{\sin(\pi z)}{w^{2z+1}}.
	\end{align}
\end{theorem}
\begin{proof}
		Using (\ref{HZetaDef}) twice, we see that for $\textup{Re}(z)>0$,
	\begin{align}\label{abc00}
		&\frac{1}{2}\left(\zeta(2z+1,iw)+\zeta(2z+1,-iw)-\frac{\cos(\pi z)}{z w^{2z}}\right)\nonumber\\
		&=\frac{1}{2}\left(\sum_{n=0}^{\infty}\frac{1}{(n+iw)^{2z+1}}+\sum_{n=0}^{\infty}\frac{1}{(n-iw)^{2z+1}}\right)-\frac{\cos(\pi z)}{2z w^{2z}}\nonumber\\
		&=\frac{1}{2}\sum_{n=1}^{\infty}\frac{1}{n^{2z+1}}\left(\left(1+\frac{iw}{n}\right)^{-2z-1}+\left(1-\frac{iw}{n}\right)^{-2z-1}\right)-\frac{\sin(\pi z)}{w^{2z+1}}-\frac{\cos(\pi z)}{2z w^{2z}}.
	\end{align}
	Now, using the generalized binomial theorem, we see that
	\begin{align}\label{abc01}
		&\frac{1}{2}\sum_{n=1}^{\infty}\frac{1}{n^{2z+1}}\left(\left(1+\frac{iw}{n}\right)^{-2z-1}+\left(1-\frac{iw}{n}\right)^{-2z-1}\right)\nonumber\\
		&=\frac{1}{2}\sum_{n=1}^{\infty}\frac{1}{n^{2z+1}} \sum_{j=0}^{\infty}\frac{(2z+1)_j}{j!}\left(\frac{w}{n}\right)^j\left((-i)^j+i^j\right)\nonumber\\
		&=\sum_{n=1}^{\infty}\frac{1}{n^{2z+1}} \sum_{j=0}^{\infty}\frac{(2z+1)_j}{j!}\left(\frac{w}{n}\right)^j \cos\left(\frac{\pi j}{2}\right)\nonumber\\
		&=\sum_{n=1}^{\infty}\frac{1}{n^{2z+1}} \sum_{j=0}^{\infty}\frac{(2z+1)_{2j}}{(2j)!}\left(\frac{-w^2}{n^2}\right)^j\nonumber\\
		&=\sum_{j=0}^{\infty}\frac{(2z+1)_{2j}}{(2j)!}\left(-w^2\right)^j\zeta(2z+2j+1).
	\end{align}
	Now, for $\textup{Re}(s)>1$, we know that \cite[p.~18, Equation (2.4.1)]{titch}
	\begin{align}\label{GammaZeta}
		\Gamma(s)\zeta(s)=\int_{0}^{\infty}\frac{t^{s-1}}{e^t-1}\, dt.
	\end{align}
	Using (\ref{GammaZeta}) with $s=2z+2j+1$ in (\ref{abc01}), we get
	\begin{align}\label{abc02}
		&\frac{1}{2}\sum_{n=1}^{\infty}\frac{1}{n^{2z+1}}\left(\left(1+\frac{iw}{n}\right)^{-2z-1}+\left(1-\frac{iw}{n}\right)^{-2z-1}\right)\nonumber\\
		&=\frac{1}{\Gamma(2z+1)}\sum_{j=0}^{\infty}\frac{\left(-w^2\right)^j}{(2j)!}\int_{0}^{\infty}\frac{t^{2z+2j}}{e^t-1}\, dt\nonumber\\
		&=\frac{1}{\Gamma(2z+1)}\int_{0}^{\infty}\frac{t^{2z}}{e^t-1} \cos(wt)\, dt,
	\end{align}
	where in the last step, we interchanged the order of summation and integration and then used the power series expansion of cosine. Also, for $0<\textup{Re}(s)<1$, we have \cite[p.~387, Formula \textbf{2.5.3.10}]{prudnikov1}
	\begin{align*}
		\int_{0}^{\infty}x^{s-1} \cos(x)\, dx = \Gamma(s)\cos\left(\frac{\pi s}{2}\right).
	\end{align*}
Letting $s=2z$, for $0<\textup{Re}(z)<1/2$, we get
	\begin{align}\label{abc03}
		\frac{\cos(\pi z)}{2z w^{2z}}=\frac{1}{\Gamma(2z+1)}\int_{0}^{\infty}t^{2z-1} \cos(wt)\, dt.
	\end{align}
	Using (\ref{abc02}) and (\ref{abc03}) in (\ref{abc00}) and then multiplying both sides of $\Gamma(2z+1)$, we obtain the desired result for $0<\textup{Re}(z)<1/2$. It is easy to see that the result holds for   $\textup{Re}(z)>0$ by analytic continuation.
\end{proof}
We next generalize the method used by Stadler \cite{dixit amm2} to derive \eqref{interchange not allowed}. 
	\begin{theorem}\label{GenMonthlyProb}
	For $w>0$ and $j\in\mathbb{N}\cup\{0\}$, we have
	\begin{align}\label{GenMonthlyProb_eqn}
		\sum_{m=1}^{\infty}\int_{0}^{\infty}\frac{t\log^j(t)\cos(wt)}{t^2+(2\pi m)^2}\, dt= \int_{0}^{\infty}\!\!\left(\sum_{m=1}^{\infty}\frac{t\log^j(t)\cos(wt)}{t^2+(2\pi m)^2}-\frac{1}{4}\log^j(t)\cos(wt)-\frac{j}{4wt}\log^{j-1}(t)\sin(wt)\right)dt.			
	\end{align}
\end{theorem}
\begin{proof}
	Integrating by parts leads to
	\begin{align*}
		\int_{0}^{\infty}\frac{t\log^j(t)\cos(wt)}{t^2+(2\pi m)^2}\, dt &= \left[\frac{t\log^j(t)\sin(wt)}{w(t^2+4\pi^2 m^2)}\right]_0^{\infty} - \frac{1}{w} \int_{0}^{\infty}\left(\frac{d}{dt}\frac{t\log^j(t)}{t^2+4\pi^2 m^2}\right)\sin(wt)\, dt\\
		&= - \frac{1}{w} \int_{0}^{\infty}\left(\frac{d}{dt}\frac{t\log^j(t)}{t^2+4\pi^2 m^2}\right)\sin(wt)\, dt,
	\end{align*}
	where, in the last step, we used $\lim_{t\to\infty} (t\log^j(t))/(t^2+4\pi^2 m^2) = 0$ for $j\in\mathbb{N}\cup\{0\}$. Again, using integration by parts, and choosing the anti-derivative of $\sin(wt)$ which vanishes at $t=0$,
	\begin{align}\label{IBP2}
		\int_{0}^{\infty}\frac{t\log^j(t)\cos(wt)}{t^2+(2\pi m)^2}\, dt &= - \frac{1}{w} \bigg\{\left[\left(\frac{d}{dt}\frac{t\log^j(t)}{t^2+4\pi^2 m^2}\right)\frac{(1-\cos(wt))}{w}\right]_0^{\infty}\nonumber\\ 
		&\quad\qquad- \frac{1}{w} \int_{0}^{\infty}\left(\frac{d^2}{dt^2}\frac{t\log^j(t)}{t^2+4\pi^2 m^2}\right)(1-\cos(wt))\, dt\bigg\} \nonumber\\ &=\frac{1}{w^2} \int_{0}^{\infty}\left(\frac{d^2}{dt^2}\frac{t\log^j(t)}{t^2+4\pi^2 m^2}\right)(1-\cos(wt))\, dt
	\end{align}
since, for $j\in\mathbb{N}\cup\{0\}$, we have
	\begin{align}\label{lim1}
		\lim_{t\to\infty} \left(\frac{d}{dt}\frac{t\log^j(t)}{t^2+4\pi^2 m^2}\right) = 0.
	\end{align}
	Hence, summing both sides of \eqref{IBP2} over $m$ from $1$ to $\infty$, we obtain
	\begin{align}\label{after summing}
	\sum_{m=1}^{\infty}\int_{0}^{\infty}\frac{t\log^j(t)\cos(wt)}{t^2+(2\pi m)^2}\, dt = \sum_{m=1}^{\infty}\frac{1}{w^2} \int_{0}^{\infty}\left(\frac{d^2}{dt^2}\frac{t\log^j(t)}{t^2+4\pi^2 m^2}\right)(1-\cos(wt))\, dt.
	\end{align}
	Our goal is to justify the interchange of the order of summation and integration on the right-hand side for which we use the Lebesgue dominated convergence theorem for series. Note that the integrand on the right can be bounded as follows:
	\begin{align*}
		\left|\left(\frac{d^2}{dt^2}\frac{t\log^j(t)}{t^2+4\pi^2 m^2}\right)(1-\cos(wt))\right|&=\bigg|\bigg(\frac{j(j-1)\log^{j-2}(t)}{t(t^2+4\pi^2 m^2)}+\frac{j(-3t^2+4\pi^2 m^2)\log^{j-1}(t)}{t(t^2+4\pi^2 m^2)^2}\nonumber\\&\quad\quad+\frac{2t^2(t^2-12\pi^2 m^2)\log^j(t)}{t(t^2+4\pi^2 m^2)^3}\bigg)(1-\cos(wt))\bigg|\nonumber\\ &\leq C\frac{t^{1+2\epsilon}}{(t^2+4\pi^2 m^2)^2}
	\end{align*}
	for any $\epsilon>0$, and where $C$ is some constant. It remains to show that $\sum_{m=1}^{\infty}\int_{0}^{\infty}\frac{t^{1+2\epsilon}\, dt}{(t^2+4\pi^2 m^2)^2}<\infty$. To that end, note that
	\begin{align}\label{reflec}
		\int_{0}^{\infty}\frac{t^{1+2\epsilon}}{(t^2+4\pi^2 m^2)^2}\, dt = \frac{\pi m}{(2\pi m)^{3-2\epsilon}} \int_{0}^{\infty}\frac{x^{\epsilon}}{(1+x)^2}\, dx.
	\end{align}
	Now for $\textup{Re}(m)>0$ and $\textup{Re}(n)>0$, and for $z\not\in\mathbb{Z}$, we have
	\begin{align*}
		\int_{0}^{\infty}\frac{x^{m-1}}{(1+x)^{m+n}}\, dx = \frac{\Gamma(m)\Gamma(n)}{\Gamma(m+n)} \quad\quad \text{and} \quad\quad \Gamma(z)\Gamma(1-z) = \frac{\pi}{\sin(\pi z)}.
	\end{align*}
	Using the first result with $m=1+\epsilon$ and $n=1-\epsilon$, and then the reflection formula with $z=\epsilon$, we obtain
	\begin{align*}
		\int_{0}^{\infty}\frac{x^{\epsilon}}{(1+x)^2}\, dx = \Gamma(1+\epsilon)\Gamma(1-\epsilon) = \epsilon \Gamma(\epsilon)\Gamma(1-\epsilon) = \frac{\pi \epsilon}{\sin(\pi \epsilon)}.
	\end{align*}
	Putting in (\ref{reflec}) gives,
	\begin{align*}
		\int_{0}^{\infty}\frac{t^{1+2\epsilon}}{(t^2+4\pi^2 m^2)^2}\, dt = \frac{\pi^2 m\epsilon}{(2\pi m)^{3-2\epsilon}\sin(\pi \epsilon)}.
	\end{align*}
	Therefore, for any $\epsilon>0$, we have
	\begin{align*}
		\sum_{m=1}^{\infty}\int_{0}^{\infty}\frac{t^{1+2\epsilon}}{(t^2+4\pi^2 m^2)^2}\, dt = \sum_{m=1}^{\infty}\frac{\pi^2 m\epsilon}{(2\pi m)^{3-2\epsilon}\sin(\pi \epsilon)} < \infty.
	\end{align*}
	Hence the interchange of the order of summation and integration on the right-hand side of \eqref{after summing} is permissible, which results in
	\begin{align*}
		\sum_{m=1}^{\infty}\int_{0}^{\infty}\frac{t\log^j(t)\cos(wt)}{t^2+(2\pi m)^2}\, dt = \frac{1}{w^2} \int_{0}^{\infty}\sum_{m=1}^{\infty}\left(\frac{d^2}{dt^2}\frac{t\log^j(t)}{t^2+4\pi^2 m^2}\right)(1-\cos(wt))\, dt.
	\end{align*}
	Now, again using integration by parts, we obtain
	\begin{align*}
		\sum_{m=1}^{\infty}\int_{0}^{\infty}\frac{t\log^j(t)\cos(wt)}{t^2+(2\pi m)^2}\, dt &= \frac{1}{w^2} \Bigg\{\left[(1-\cos(wt))\left(\sum_{m=1}^{\infty}\frac{d}{dt}\frac{t\log^j(t)}{t^2+4\pi^2 m^2}\right)\right]_0^{\infty}\\&\quad\quad-w \int_{0}^{\infty}\sum_{m=1}^{\infty}\left(\frac{d}{dt}\frac{t\log^j(t)}{t^2+4\pi^2 m^2}\right)\sin(wt)\, dt \Bigg\}\\ &= \frac{-1}{w} \int_{0}^{\infty}\sum_{m=1}^{\infty}\left(\frac{d}{dt}\frac{t\log^j(t)}{t^2+4\pi^2 m^2}\right)\sin(wt)\, dt,
	\end{align*}
	where we used (\ref{lim1}) in the last step. Applying the chain rule gives 
	\begin{align}\label{chainRule}
		\sum_{m=1}^{\infty}\int_{0}^{\infty}\frac{t\log^j(t)\cos(wt)}{t^2+(2\pi m)^2}\, dt &= \frac{-1}{w} \int_{0}^{\infty}\bigg\{\log^j(t)\sum_{m=1}^{\infty}\left(\frac{d}{dt}\frac{t}{t^2+4\pi^2 m^2}\right)\nonumber\\&\quad\quad\quad\quad+\frac{j\log^{j-1}(t)}{t}\sum_{m=1}^{\infty}\frac{t}{t^2+4\pi^2 m^2}\bigg\}\sin(wt)\, dt \nonumber\\ &= \frac{-1}{w} \int_{0}^{\infty}\log^j(t)\sin(wt)\sum_{m=1}^{\infty}\left(\frac{d}{dt}\frac{t}{t^2+4\pi^2 m^2}\right)\, dt\nonumber\\&\quad-\frac{1}{w}\int_{0}^{\infty}\frac{j\log^{j-1}(t)}{t}\sin(wt)\sum_{m=1}^{\infty}\frac{t}{t^2+4\pi^2 m^2}\, dt.
	\end{align}
	Now, we use integration by parts to evaluate the first integral on the right-hand side by choosing the anti-derivative of $\sum_{m=1}^{\infty}\left(\frac{d}{dt}\frac{t}{t^2+4\pi^2 m^2}\right)$ which vanishes as $t\to\infty$. Thus,
	\begin{align*}
		\int_{0}^{\infty}\log^j(t)&\sin(wt)\sum_{m=1}^{\infty}\left(\frac{d}{dt}\frac{t}{t^2+4\pi^2 m^2}\right)\, dt = \left[\log^j(t)\sin(wt)\left(\sum_{m=1}^{\infty}\frac{t}{t^2+4\pi^2 m^2}-\frac{1}{4}\right)\right]_0^{\infty} \\&\quad - \int_{0}^{\infty} \left(\frac{j\log^{j-1}(t)}{t}\sin(wt)+w\log^j(t)\cos(wt)\right) \left(\sum_{m=1}^{\infty}\frac{t}{t^2+4\pi^2 m^2}-\frac{1}{4}\right)\, dt.
	\end{align*}
	Now use the well-known fact  $\lim_{t\to\infty}\sum_{m=1}^{\infty}t/(t^2+4\pi^2 m^2)=1/4$ to get
	\begin{align*}
		\int_{0}^{\infty}\log^j(t)&\sin(wt)\sum_{m=1}^{\infty}\left(\frac{d}{dt}\frac{t}{t^2+4\pi^2 m^2}\right)\, dt = - \int_{0}^{\infty}\frac{j\log^{j-1}(t)}{t}\sin(wt)\sum_{m=1}^{\infty}\frac{t}{t^2+4\pi^2 m^2}\, dt \\&- \int_{0}^{\infty}\left(\sum_{m=1}^{\infty}\frac{wt\log^j(t)\cos(wt)}{t^2+4\pi^2 m^2}-\frac{w}{4}\log^j(t)\cos(wt)-\frac{j}{4t}\log^{j-1}(t)\sin(wt)\right)\, dt.
	\end{align*}
	Putting the above result in (\ref{chainRule}), we get (\ref{GenMonthlyProb_eqn}).
\end{proof}
\begin{remark}
	It is easy to see that letting $j=0$ in \eqref{GenMonthlyProb_eqn} leads to  \eqref{interchange not allowed}.
\end{remark}
	\begin{theorem}\label{Gen3.4}
		Let $b_{k,j}$ and $	\mathscr{B}_{j}(w)$ be defined in \eqref{bkj} and \eqref{Bjw} respectively. 
	For $\textup{Re}(w)>0$ and $k\in\mathbb{N}\cup\{0\}$, we have
	\begin{align}\label{Gen3.4_eqn}
		4\sum_{m=1}^{\infty}&\int_{0}^{\infty}\frac{u\cos(u)\log^k(u/w)}{u^2+(2\pi mw)^2}\, du = \sum_{j=0}^{k} (-1)^{j-1} b_{k+1,j}\,\mathscr{B}_j(w).
	\end{align}
\end{theorem}
\begin{proof}
We first prove the result for $0<w<1$ and then extend it to Re$(w)>0$ by analytic continuation. From \cite[p.~191]{con}, for $t\neq0$, we know
	\begin{align*}
		\sum_{m=1}^{\infty}\frac{t}{t^2+4m^2\pi^2}=\frac{1}{2}\left(\frac{1}{e^t-1}-\frac{1}{t}+\frac{1}{2}\right).
	\end{align*}
	Using the above result in (\ref{GenMonthlyProb_eqn}), we get
	\begin{align}\label{abc04}
		\sum_{m=1}^{\infty}\int_{0}^{\infty}\frac{t\log^j(t)\cos(wt)}{t^2+(2\pi m)^2}\, dt = \int_{0}^{\infty}\left(\frac{\log^j(t)\cos(wt)}{2}\left(\frac{1}{e^t-1}-\frac{1}{t}\right)-\frac{j}{4wt}\log^{j-1}(t)\sin(wt)\right)\, dt.
	\end{align}
	Also, for $0<\textup{Re}(s)<1$, we have \cite[p.~387, Formula \textbf{2.5.3.10}]{prudnikov1}
	\begin{align*}
		\int_{0}^{\infty}x^{s-1} \sin(x)\, dx = \Gamma(s)\sin\left(\frac{\pi s}{2}\right).
	\end{align*}
	Putting $s=2z$, for $0<\textup{Re}(z)<1/2$, we get
	\begin{align}\label{abc05}
		\frac{\sin(\pi z)}{2z w^{2z}}=\frac{1}{\Gamma(2z+1)}\int_{0}^{\infty}t^{2z-1} \sin(wt)\, dt.
	\end{align}
	Add $\displaystyle\Gamma(2z+1)\frac{\sin(\pi z)}{2w^{2z+1}}$ to both sides of (\ref{sumHZeta_eqn}) and then substitute (\ref{abc05}) in the resulting equation to get
	\begin{align*}
		\frac{\Gamma(2z+1)}{2}&\left\{\zeta(2z+1,iw)+\zeta(2z+1,-iw)-\frac{\cos(\pi z)}{z w^{2z}}+\frac{\sin(\pi z)}{w^{2z+1}}\right\}\nonumber\\
		&= \int_{0}^{\infty}\left[t^{2z}\left(\frac{1}{e^t-1}-\frac{1}{t}\right) \cos(wt) - \frac{z}{w}t^{2z-1}\sin(wt)\right]\, dt.
	\end{align*}
	Take the $k^{\textup{th}}$ derivative on both sides with respect to $z$ and then let $z\to0$ to have
	\begin{align}\label{DerTBT1}
	\lim_{z\to0}\frac{d^k}{dz^k}	\frac{\Gamma(2z+1)}{2}&\left\{\zeta(2z+1,iw)+\zeta(2z+1,-iw)-\frac{\cos(\pi z)}{z w^{2z}}+\frac{\sin(\pi z)}{w^{2z+1}}\right\}\nonumber\\
		&= \lim_{z\to0}\frac{d^k}{dz^k}\int_{0}^{\infty}\left[t^{2z}\left(\frac{1}{e^t-1}-\frac{1}{t}\right) \cos(wt) - \frac{z}{w}t^{2z-1}\sin(wt)\right]\, dt.
	\end{align}
	The advantage of adding $\displaystyle\Gamma(2z+1)\frac{\sin(\pi z)}{2w^{2z+1}}$ to both sides of (\ref{sumHZeta_eqn}), thereby having \eqref{DerTBT1}, is that the order of $\lim_{z\to0}\frac{d^k}{dz^k}$ and the integral on the resulting right-hand side can now be interchanged. This is easily justified using \cite[p.~30, Theorem 2.3]{temme}. The task before us now is to evaluate the limits in \eqref{DerTBT1}. First,
	\begin{align}\label{abc06}
		\lim_{z\to0}&\frac{d^k}{dz^k}\int_{0}^{\infty}\left[t^{2z}\left(\frac{1}{e^t-1}-\frac{1}{t}\right) \cos(wt) - \frac{z}{w}t^{2z-1}\sin(wt)\right]\, dt\nonumber\\
		&=\int_{0}^{\infty}\left[2^k \log^k(t)\left(\frac{1}{e^t-1}-\frac{1}{t}\right) \cos(wt) - \frac{k}{wt}2^{k-1}\log^{k-1}(t)\sin(wt)\right]\, dt\nonumber\\
		&=2^{k+1}\int_{0}^{\infty}\left(\frac{\log^k(t)\cos(wt)}{2}\left(\frac{1}{e^t-1}-\frac{1}{t}\right)-\frac{k}{4wt}\log^{k-1}(t)\sin(wt)\right)\, dt\nonumber\\
		&=2^{k+1}\sum_{m=1}^{\infty}\int_{0}^{\infty}\frac{t\log^k(t)\cos(wt)}{t^2+(2\pi m)^2}\, dt\nonumber\\
		&=2^{k+1}\sum_{m=1}^{\infty}\int_{0}^{\infty}\frac{u\cos(u)\log^k(u/w)}{u^2+(2\pi mw)^2}\, du,
	\end{align}
	where the second-to-last step is obtained using (\ref{abc04}). By Leibniz's rule,
	\begin{align}\label{abc07}
		\lim_{z\to0}&\frac{d^k}{dz^k}\frac{\Gamma(2z+1)}{2}\left\{\zeta(2z+1,iw)+\zeta(2z+1,-iw)-\frac{\cos(\pi z)}{z w^{2z}}+\frac{\sin(\pi z)}{w^{2z+1}}\right\}\nonumber\\
		&=\lim_{z\to0}\sum_{j=0}^{k}\binom{k}{j}\frac{d^{k-j}}{dz^{k-j}}\Gamma(2z+1)\frac{d^j}{dz^j}\left(\frac{1}{2}\left\{\zeta(2z+1,iw)+\zeta(2z+1,-iw)-\frac{\cos(\pi z)}{z w^{2z}}+\frac{\sin(\pi z)}{w^{2z+1}}\right\}\right).
	\end{align}
	From \eqref{hurwitzlaurent} and \eqref{shirasaka result},
	\begin{align*}
		\zeta(s,w)=\frac{1}{s-1}+\sum_{\ell=0}^{\infty}\frac{(-1)^{\ell-1}\psi_{\ell}(w)}{\ell!}(s-1)^{\ell}.
	\end{align*}
	Replace $s$ by $2z+1$ and $w$ by $\pm iw$, take $j^{\textup{th}}$ derivative on both sides, and then let $z\to0$ to get
	\begin{align}\label{abc08}
		\lim_{z\to0}\frac{d^j}{dz^j}\left(\zeta(2z+1,\pm iw)-\frac{1}{2z}\right) = -(-2)^j\psi_{j}(\pm iw).
	\end{align}
	Next, we know
	\begin{align*}
		\frac{\sin(\pi z)}{w^{2z+1}}=\frac{e^{i\pi z}-e^{-i\pi z}}{2i w^{2z+1}} =\frac{1}{2iw}\left\{(-iw)^{-2z}-(iw)^{-2z}\right\}.
	\end{align*}
	Taking $j^{\textup{th}}$ derivative on both sides with respect to $z$ gives
	\begin{align*}
		\frac{d^j}{dz^j}\left(\frac{\sin(\pi z)}{w^{2z+1}}\right) = \frac{1}{2iw}\left\{(-iw)^{-2z}(-2)^j\log^j(-iw)-(iw)^{-2z}(-2)^j\log^j(iw)\right\}.
	\end{align*}
	Now letting $z\to0$ gives
	\begin{align}\label{abc10}
		\lim_{z\to0}\frac{d^j}{dz^j}\left(\frac{\sin(\pi z)}{w^{2z+1}}\right) = \frac{(-2)^j}{2iw} \left\{\log^j(-iw)-\log^j(iw)\right\}.
	\end{align}
	Next, we know
	\begin{align*}
		\frac{\cos(\pi z)}{z w^{2z}}&=\frac{e^{i\pi z}+e^{-i\pi z}}{2z w^{2z}} =\frac{1}{2z} \left\{(-iw)^{-2z}+(iw)^{-2z}\right\}\\ &= \frac{1}{2z}\sum_{\ell=0}^{\infty} \frac{(-2z)^{\ell}}{\ell !}\left\{ \log^{\ell}(-iw)+\log^{\ell}(iw) \right\}\\ &= \frac{1}{z}+\frac{1}{2}\sum_{\ell=1}^{\infty} \frac{(-2)^{\ell}\left\{\log^{\ell}(-iw)+\log^{\ell}(iw)\right\}}{\ell !} z^{\ell-1}.
	\end{align*}
	Therefore,
	\begin{align*}
		\frac{1}{z}-\frac{\cos(\pi z)}{z w^{2z}} = \sum_{\ell=0}^{\infty} \frac{(-2)^{\ell}\left\{\log^{\ell+1}(-iw)+\log^{\ell+1}(iw)\right\}}{(\ell+1)!} z^{\ell}.
	\end{align*}
	Taking $j^{\textup{th}}$ derivative on both sides with respect to $z$  and letting $z\to0$ gives
	\begin{align}\label{abc11}
		\lim_{z\to0}\frac{d^j}{dz^j}\left(\frac{1}{z}-\frac{\cos(\pi z)}{z w^{2z}}\right) = \frac{(-2)^j}{j+1} \left\{\log^{j+1}(-iw)+\log^{j+1}(iw)\right\}.
	\end{align}
	Adding (\ref{abc08}), (\ref{abc10}) and (\ref{abc11}) gives,
	\begin{align}\label{psiExp}
		\lim_{z\to0}\frac{d^j}{dz^j}\left(\zeta(2z+1,iw)+\zeta(2z+1,-iw)-\frac{\cos(\pi z)}{z w^{2z}}+\frac{\sin(\pi z)}{w^{2z+1}}\right)
	=-(-2)^j\mathscr{B}_{j}(w),
	\end{align}
	where $\mathscr{B}_j(w)$ is defined in \eqref{Bjw}. 
	Substituting the above limit in (\ref{abc07}) and using \eqref{bkj} gives
	\begin{align}\label{abc12}
		&\lim_{z\to0}\frac{d^k}{dz^k}\frac{\Gamma(2z+1)}{2}\left\{\zeta(2z+1,iw)+\zeta(2z+1,-iw)-\frac{\cos(\pi z)}{z w^{2z}}+\frac{\sin(\pi z)}{w^{2z+1}}\right\}\nonumber\\
		&=\sum_{j=0}^{k} 2^{k-j} b_{k+1,j} (-2)^{j-1}\mathscr{B}_j(w).
	\end{align}
	From \eqref{DerTBT1}, \eqref{abc06} and \eqref{abc12}, we obtain the desired result for $0<w<1$. The identity can then be extended to Re$(w)>0$ by analytic continuation.
\end{proof}

The above theorem has two interesting results as its corollaries. The first one given below was established in \cite[Theorem 2.2]{DGKM} using a generalized Poisson summation formula due to A. P. Guinand.
\begin{corollary}\label{nagoya result k=0} 
	For \textup{Re}$(w)>0$,
	\begin{align*}
		\sum_{m=1}^\infty\int_0^\infty\frac{t\cos(t)}{t^2+4\pi^2 m^2w^2}\ dt=\frac{1}{2}\left\{\log(w)-\frac{1}{2}\left(\psi\left(iw\right)+\psi\left(-iw\right)\right)\right\}.
	\end{align*}
\end{corollary}
\begin{proof}
Let $k=0$ in Theorem \ref{Gen3.4}, use the fact that $b_{1,0}=1$ and simplify.
\end{proof}
Theorem \ref{Gen3.4} also recovers a result of Banerjee, Gupta and the second author \cite[Theorem 3.4]{bdg_log} whose proof is quite long and employs the theory of Mellin transforms. 
\begin{corollary}\label{Thm 3.4 of bdg_log}
For $\textup{Re}(w)>0$, we have
\begin{align*}
	4\sum_{m=1}^{\infty}\int_{0}^{\infty}\frac{u\cos(u)\log(u/w)}{u^2+(2\pi mw)^2}\, du
	&=\psi_1(iw)-\frac{1}{2}\log^{2}(iw)+\psi_1(-iw)-\frac{1}{2}\log^{2}(-iw)+\frac{\pi}{2w}\nonumber\\
	&\quad+\gamma\left(\psi(iw)+\psi(-iw)-2\log(w)\right).
\end{align*}
\end{corollary}
\begin{proof}
Let $k=1$ in Theorem \ref{Gen3.4} and use the facts that $b_{2,0}=-\gamma$, $b_{2,1}=1$ and that $\log(iw)-\log(-iw)=i\pi$ for Re$(w)>0$.
\end{proof}

\section{Proof of the inversion formula}\label{inversion formula}

We begin with a lemma.
%
\begin{lemma}\label{interchange}
	For $-1<a<1$, $y>0$, and $k\in\mathbb{N}\cup\{0\}$,
\begin{align}\label{zxcvb}
	\lim_{a\to0}\frac{d^k}{da^k} \sum_{m=1}^\infty \sum_{\ell=1}^{\infty} \int_{0}^{\infty}\frac{t\cos(t)\left(\frac{t}{2\pi m}\right)^a}{t^2+\left(\frac{4\pi^2 m\ell}{y}\right)^2}\, dt = \sum_{m=1}^\infty \sum_{\ell=1}^{\infty} \int_{0}^{\infty}\frac{t\cos(t)\log^k\left(\frac{t}{2\pi m}\right)}{t^2+\left(\frac{4\pi^2 m\ell}{y}\right)^2}\, dt.
\end{align}
\end{lemma}
\begin{proof}
We first obtain the asymptotic formula of the integral
	\begin{align*}
		f(n,a):=\int_{0}^{\infty}\frac{t^{1+a}\cos(t)}{t^2+\left(\frac{4\pi^2 n}{y}\right)^2}\, dt
	\end{align*}
	as $n\to\infty$. Letting $w=\frac{4\pi^2 n}{y}$ in \eqref{cos wala}, employing $\Gamma(a)\sin(\pi a) = \frac{\pi}{\Gamma(1-a)}$ and using \cite[Remark 1]{dkk}, we get
	\begin{align*}
		f(n,a) &=\frac{\pi}{2\sin(\pi a/2)}\left\{\frac{1}{\Gamma(1-a)} {}_1F_{2}\left(1;\frac{1-a}{2},1-\frac{a}{2};\frac{4\pi^4n^2}{y^2}\right)-\left(\frac{4\pi^2n}{y}\right)^a\cosh\left(\frac{4\pi^2 n}{y}\right)\right\} \nonumber\\&=\sqrt{\frac{\pi}{2}}\left(\frac{4\pi^2n}{y}\right)^{\frac{a}{2}}  {}_{\frac{1}{2}}K_{\frac{a}{2}} \left(\frac{4\pi^2n}{y},0\right),
	\end{align*}
	where ${}_\mu K_{\nu}(z, w)$  is defined \cite[Equation (1.17)]{dkk} for $\nu\in\mathbb{C}\backslash\left(\mathbb{Z}\backslash\{0\}\right)$, and $z, \mu, w\in\mathbb{C}$ such that $\mu+w\neq-\frac{1}{2}, -\frac{3}{2}, -\frac{5}{2},\cdots$, by
	\begin{align*}
		{}_{\mu}K_{\nu}(z, w)&:=\frac{\pi z^w 2^{\mu+\nu-1}}{\sin(\nu\pi)}\bigg\{\left(\frac{z}{2}\right)^{-\nu}\frac{\Gamma(\mu+w+\tfrac{1}{2})}{\Gamma(1-\nu)\Gamma(w+\tfrac{1}{2}-\nu)}\pFq12{\mu+w+\tfrac{1}{2}}{w+\tfrac{1}{2}-\nu,1-\nu}{\frac{z^2}{4}}\nonumber\\
		&\quad\quad\quad\quad\quad\quad-\left(\frac{z}{2}\right)^{\nu}\frac{\Gamma(\mu+\nu+w+\tfrac{1}{2})}{\Gamma(1+\nu)\Gamma(w+\tfrac{1}{2})}\pFq12{\mu+\nu+w+\tfrac{1}{2}}{w+\tfrac{1}{2},1+\nu}{\frac{z^2}{4}}\bigg\},
	\end{align*}
	with ${}_{\mu}K_{0}(z, w)=\lim_{\nu\to0}{}_{\mu}K_{\nu}(z, w)$.
	Now using \cite[Lemma 7.1]{dkk}, we get
	\begin{align*}
		f(n,a) = \frac{\pi^{3/2} 2^{a+1}y^{2}}{(4\pi^2n)^2\sin\left(\frac{\pi a}{2}\right)} \left\{\frac{-1}{\Gamma\left(\frac{-1-a}{2}\right)\Gamma\left(\frac{-a}{2}\right)}+\mathcal{O}_{a,y}\left(\frac{1}{|n|^2}\right)\right\}=\mathcal{O}_{a,y}\left(\frac{1}{n^2}\right).
	\end{align*}
This implies that the double sum on the left-hand side of \eqref{zxcvb} converges absolutely and uniformly on compact subsets of $-1<a<1$, and hence
\begin{align}\label{abcde}
	\lim_{a\to0}\frac{d^k}{da^k} \sum_{m=1}^\infty \sum_{\ell=1}^{\infty} \int_{0}^{\infty}\frac{t\cos(t)\left(\frac{t}{2\pi m}\right)^a}{t^2+\left(\frac{4\pi^2 m\ell}{y}\right)^2}\, dt = \sum_{m=1}^\infty \sum_{\ell=1}^{\infty} \lim_{a\to0}\frac{d^k}{da^k} \int_{0}^{\infty}\frac{t\cos(t)\left(\frac{t}{2\pi m}\right)^a}{t^2+\left(\frac{4\pi^2 m\ell}{y}\right)^2}\, dt.
\end{align}
Next, we will use Theorem \ref{duis} in order to differentiate under the integral sign.
Assume 
\begin{equation*}
h(x,u):=\frac{x^{1-u} \cos(x)}{x^2+c},
\end{equation*}
where $c$ is a constant. Then,
$\frac{\partial}{\partial u}h(x,u)=-\frac{x^{1-u} \cos(x) \log(x)}{x^2+c}$.
Observe that $h(x,u)$ and $\frac{\partial}{\partial u}h(x,u)$ are continuous on $[0,\infty)\times [0,1/2]$. Also, we know that $\int_{0}^{\infty} h(x,u)\, dx$ converges for atleast one $u_0$ in $[0,1/2]$, in fact, for all $u_0$ in this interval as can be seen from \eqref{cos wala}. Thus, in order to use Theorem \ref{duis}, it remains to show the uniform convergence of $\int_{0}^{\infty} \frac{\partial}{\partial u}h(x,u)\, dx$ for $u\in [0,1/2]$. Denote this integral by $-J$. Now
\begin{align*}
	 J = \int_{0}^{1} \frac{x^{1-u} \cos(x) \log(x)}{x^2+c}\, dx + \int_{1}^{\infty} \frac{x^{1-u} \cos(x) \log(x)}{x^2+c}\, dx =: J_1 + J_2,
\end{align*}
where $u\in [0,1/2]$. Now
\begin{align}\label{mnb}
	J_1 &= \frac{1}{2}\int_{0}^{1} \frac{x^{1-u} e^{ix} \log(x)}{x^2+c}\, dx + \frac{1}{2}\int_{0}^{1} \frac{x^{1-u} e^{-ix} \log(x)}{x^2+c}\, dx \nonumber\\&= -\frac{1}{8}\int_{1}^{\infty} \frac{t^{\frac{u}{2}-1} e^{\frac{i}{\sqrt{t}}} \log(t)}{1+tc}\, dt - \frac{1}{8}\int_{1}^{\infty} \frac{t^{\frac{u}{2}-1} e^{\frac{-i}{\sqrt{t}}} \log(t)}{1+tc}\, dt,
\end{align}
where, we substituted $x = 1/\sqrt{t}$. With $u=b-1$, the first integral in the above equation is nothing but the integral $I_2$ in \cite[p.~1715]{bdg_log}, which was shown to be uniformly convergent in $1\leq b\leq 3/2$. The exact same argument also yields the uniform convergence of the second integral in \eqref{mnb}.  
Thus, $J_1$ converges uniformly in $0\leq u\leq 1/2$.
 
The uniform convergence of $J_2$ on $[0,1/2]$ is also proved in \cite[pp.~1716]{bdg_log}\footnote{See the sum of two integrals $J_2$ and $J_3$ considered there with $b=u+1$.}. Therefore, $J$ is uniformly convergent on $[0,1/2]$. 

Now an application of Theorem \ref{duis} with $u=-a$ and $c=\left(4\pi^2 m\ell/y\right)^2$ permits the interchange of the order of integration and differentiation. A similar argument can be given for higher derivatives so that
\begin{equation}\label{additional}
\lim_{a\to0}\frac{d^k}{da^k} \int_{0}^{\infty}\frac{t\cos(t)\left(\frac{t}{2\pi m}\right)^a}{t^2+\left(\frac{4\pi^2 m\ell}{y}\right)^2}\, dt=\lim_{a\to0}\int_{0}^{\infty}\frac{d^k}{da^k}\frac{t\cos(t)\left(\frac{t}{2\pi m}\right)^a}{t^2+\left(\frac{4\pi^2 m\ell}{y}\right)^2}\, dt.
\end{equation}
 Moreover, the uniform convergence of the integral on the right-hand side of \eqref{additional} in $-1/2\leq a\leq 0$ also allows us to interchange the order of integration and the limit on the right-hand side of \eqref{additional}. 
 
 Equation \eqref{zxcvb} now follows from \eqref{abcde} and \eqref{additional}.
\end{proof}

	\begin{proof}[Theorem \textup{\ref{lamb_logk}}][]
	
	
It suffices to work with real $a$ such that $-1<a<1$ as we will let $a\to0$ at the end in order to derive \eqref{lamb_logk_eqn}. Also, we first prove the result for $y>0$ and then extend it to Re$(y)>0$ by analytic continuation.

	Invoking (\ref{cos wala}) with $w=4\pi^2n/y$ in \eqref{moved to the introduction} results in
	\begin{align}\label{ToBeDiff}
		\sum_{n=1}^\infty  \sigma_a(n)e^{-ny}+C(a, y)
		&=\frac{4}{y}(2\pi)^{-a}\sum_{n=1}^\infty n^{-a} \sigma_{a}(n) \int_{0}^{\infty}\frac{t^{1+a}\cos(t)}{t^2+\left(\frac{4\pi^2 n}{y}\right)^2}\, dt\nonumber\\
		&=\frac{4}{y}\sum_{m=1}^\infty \sum_{\ell=1}^{\infty} \int_{0}^{\infty}\frac{t\cos(t)\left(\frac{t}{2\pi m}\right)^a}{t^2+\left(\frac{4\pi^2 m\ell}{y}\right)^2}\, dt,
	\end{align}
	where 
	\begin{equation*}
	C(a, y):=\frac{1}{2}\left(\left(\frac{2\pi}{y}\right)^{1+a}\mathrm{cosec}\left(\frac{\pi a}{2}\right)+1\right)\zeta(-a)-\frac{1}{y}\zeta(1-a),
	\end{equation*}
	and where we used the fact $n^{-a}\sigma_a(n) = \sigma_{-a}(n) = \sum_{m\ell=n}m^{-a}$ in the last step. Now we take $k^{\textup{th}}$ derivative on both sides of \eqref{ToBeDiff} with respect to $a$, where $k\in\mathbb{N}\cup\{0\}$, and then let $a\to0$. Along with Lemma \ref{interchange}, this gives
		\begin{align}\label{ToBeDiffadded}
		\lim_{a\to0}\frac{d^k}{da^k}\sum_{n=1}^\infty  \sigma_a(n)e^{-ny}+\lim_{a\to0}\frac{d^k}{da^k}C(a, y)
		&=\frac{4}{y}\sum_{m=1}^\infty \sum_{\ell=1}^{\infty} \int_{0}^{\infty}\frac{t\cos(t)\log^{k}\left(\frac{t}{2\pi m}\right)}{t^2+\left(\frac{4\pi^2 m\ell}{y}\right)^2}\, dt.
	\end{align}
We now work with each of the expressions in the above equation. Since
	\begin{align*}
		\sum_{n=1}^\infty \sigma_a(n)e^{-ny} 
		= \sum_{n=1}^\infty \frac{n^a}{e^{ny}-1},
	\end{align*}
	we have
	\begin{align}\label{Diff01}
		\lim_{a\to0}\frac{d^k}{da^k} \sum_{n=1}^\infty  \sigma_a(n)e^{-ny} 
		= \sum_{n=1}^\infty \frac{\log^k(n)}{e^{ny}-1}.
	\end{align}
	The functional equation of the Riemann zeta function is given by \cite[p.~13, eqn. (2.1.1)]{titch}
	\begin{align}\label{zetaFunctionaleqn}
		\zeta(s) = 2^s \pi^{s-1} \sin\left(\frac{\pi s}{2}\right) \Gamma(1-s) \zeta(1-s).
	\end{align}
	Taking $s=-a$ gives
	\begin{align*}
		(2\pi)^a \zeta(-a)\mathrm{cosec}\left(\frac{\pi a}{2}\right) = \frac{-\Gamma(1+a) \zeta(1+a)}{\pi}.
	\end{align*}
	We now rewrite $C(a, y)$ as
	\begin{align}\label{beforeSer}
		C(a, y)
		&= \frac{-1}{y^{a+1}}\left\{\Gamma(1+a)\zeta(1+a)-\frac{1}{a}\right\}+\frac{1}{y}\frac{(1-y^{-a})}{a}+\frac{1}{2}\zeta(-a)-\frac{1}{y}\left(\zeta(1-a)+\frac{1}{a}\right).
	\end{align}
	The power series expansions of the functions occurring in \eqref{beforeSer} around $a=0$ are given next. From \cite[Corollary 5]{arakawa-kaneko}, we have
	\begin{align}
		\Gamma(1+a)\zeta(1+a)-\frac{1}{a} &= \sum_{n=0}^{\infty} c_n a^n,\label{laurent1}
	\end{align}
where $c_n$ are defined in \eqref{cNDef} whereas
\begin{align}
		y^{-a} &= \sum_{j=0}^{\infty} \frac{(-a\log(y))^j}{j!}\label{laurent2}
	\end{align}
is well-known. From \cite[Equation (9)]{ApostolZeta},
	\begin{align*}
		\zeta(-a) &= \frac{1}{\pi}\sum_{n=0}^{\infty} \left(\sum_{\ell=-1}^{n-1}c_{\ell}\frac{\Im(z_0^{n-\ell})}{(n-\ell)!}\right) a^n,
	\end{align*}
	where $z_0$ is defined in \eqref{z}. (Observe that from \eqref{cNDef}, we have  $c_{-1}=1$.)
	Moreover, from \eqref{hurwitzlaurent},
	\begin{align*}
			\zeta(1-a)+\frac{1}{a} &= \sum_{n=0}^{\infty} \frac{\gamma_n}{n!} a^n,
	\end{align*}
	Putting in (\ref{beforeSer}) gives,
	\begin{align*}
	C(a, y) &= \frac{-1}{y} \sum_{n=0}^{\infty} \left(\sum_{\ell=0}^{n}c_\ell\frac{(-\log(y))^{n-\ell}}{(n-\ell)!}\right) a^n- \frac{1}{y} \sum_{n=0}^{\infty} \frac{(-\log(y))^{n+1}}{(n+1)!} a^n \\ 
	&\quad+\frac{1}{2\pi}\sum_{n=0}^{\infty} \left(\sum_{\ell=-1}^{n-1}c_{\ell}\frac{\Im(z_0^{n-\ell})}{(n-\ell)!}\right) a^n - \frac{1}{y}\sum_{n=0}^{\infty} \frac{\gamma_n}{n!} a^n.
	\end{align*}
	Therefore,
	\begin{align}\label{Diff02}
		\lim_{a\to0}\frac{d^k}{da^k} C(a, y) &= -\frac{k!}{y} \bigg\{\sum_{\ell=0}^{k}c_\ell\frac{(-\log(y))^{k-\ell}}{(k-\ell)!}+\frac{(-\log(y))^{k+1}}{(k+1)!}-\frac{y}{2\pi}\left(\sum_{\ell=-1}^{k-1}c_{\ell}\frac{\Im(z_0^{k-\ell})}{(k-\ell)!}\right)+\frac{\gamma_k}{k!}\bigg\} \nonumber\\&= -\frac{k!}{y}\bigg\{\frac{\gamma_k}{k!}+\sum_{\ell=-1}^{k}\frac{c_{\ell}}{(k-\ell)!}\left(\log^{k-\ell}\left(\frac{1}{y}\right)-\frac{y}{2\pi}\Im(z_0^{k-\ell})\right)\bigg\},
	\end{align}	
	where, we again used $c_{-1}=1$ as well as the obvious fact $\textup{Im}(1)=0$. Now, using binomial theorem,
	\begin{align*}
		\sum_{\ell=1}^{\infty} \int_{0}^{\infty}\frac{t\cos(t)\log^k\left(\frac{t}{2\pi m}\right)}{t^2+\left(\frac{4\pi^2 m\ell}{y}\right)^2}\, dt &= \sum_{\ell=1}^{\infty}\int_{0}^{\infty}\frac{t\cos(t)\left[\log\left(\frac{1}{y}\right)+\log\left(\frac{ty}{2\pi m}\right)\right]^k}{t^2+\left(\frac{4\pi^2 m\ell}{y}\right)^2}\, dt \\&= \sum_{n=0}^{k} \binom{k}{n} \log^{k-n}\left(\frac{1}{y}\right) \sum_{\ell=1}^{\infty}\int_{0}^{\infty}\frac{t\cos(t)\log^n\left(\frac{ty}{2\pi m}\right)}{t^2+\left(\frac{4\pi^2 m\ell}{y}\right)^2}\, dt.
	\end{align*}
	But an application of Theorem \ref{Gen3.4} with $w=2\pi m/y$ gives
	\begin{align*}
		4\sum_{\ell=1}^{\infty}\int_{0}^{\infty}\frac{t\cos(t)\log^n\left(\frac{ty}{2\pi m}\right)}{t^2+\left(\frac{4\pi^2 m\ell}{y}\right)^2}\, dt = \sum_{j=0}^{n} (-1)^{j-1}b_{n+1,j}\, \mathscr{B}_j\left(\frac{2\pi m}{y}\right),
	\end{align*}
whence we have
\begin{align}\label{addedDiff03}
\frac{4}{y}\sum_{m=1}^\infty \sum_{\ell=1}^{\infty} \int_{0}^{\infty}\frac{t\cos(t)\log^{k}\left(\frac{t}{2\pi m}\right)}{t^2+\left(\frac{4\pi^2 m\ell}{y}\right)^2}\, dt=\frac{1}{y}\sum_{n=0}^{k} \binom{k}{n} \log^{k-n}\left(\frac{1}{y}\right) \sum_{j=0}^{n} (-1)^{j-1} b_{n+1,j}\, \sum_{m=1}^{\infty} \mathscr{B}_j\left(\frac{2\pi m}{y}\right).
\end{align}
From \eqref{ToBeDiffadded}, \eqref{Diff01}, \eqref{Diff02} and \eqref{addedDiff03}, we arrive at (\ref{lamb_logk_eqn}) for $y>0$. The result now follows for all $y$ with Re$(y)>0$ by analytic continuation.
\end{proof}

\section{Supplementary results}\label{supplementary}
	Ishibashi \cite[Theorem 1]{ishibashi} gave a Plana-type formula which involves a polynomial in $\log(t)$ defined by
\begin{equation}\label{Skt}
	S_k(t):=\sum_{j=0}^{k-1}a_{k, j}\log^{j}(t), 
\end{equation}
where $a_{k, j}$ are recursively defined by
\begin{equation}\label{akj}
	a_{k, j}=-\sum_{r=0}^{k-2}\binom{k-1}{r}\G^{(k-r-1)}(1)a_{r+1, j},\quad 0\leq j\leq k-2,
\end{equation}
with $a_{1,0}=1$ and $a_{k, k-1}=1$. Sathyanarayana, Sharan and the second author \cite[Lemma 3.1]{dss2} also gave the following formula for $k,j\in\mathbb{N}$ such that $k-j\geq1$:
\begin{equation}\label{akj1}
	a_{k,j} = \binom{k-1}{j}\lim_{z\to1}\frac{d^{k-j-1}}{dz^{k-j-1}}\left(\frac{1}{\Gamma(z)}\right).
\end{equation}

\begin{proposition}\label{Propos1}
Let $b_{k,j}$ be defined in \eqref{bkj}. For $k,\ell\in\mathbb{N}\cup\{0\}$ such that $\ell\leq k-1$, we have
	\begin{align}
		\sum_{j=0}^{k-\ell} a_{k+1,j+\ell} b_{j+\ell+1,\ell} = &0,\label{ab}\\
		\sum_{j=0}^{k-\ell} b_{k+1,j+\ell} a_{j+\ell+1,\ell} = &0.\label{ba}
	\end{align}
	Equivalently, if $A$ and $B$ denote the $k\times k$ matrices
	\begin{align*}
		A:=\begin{bmatrix} a_{1,0} & 0 & 0 & \cdots & 0 \\ a_{2,0} & a_{2,1} & 0 & \cdots & 0 \\ a_{3,0} & a_{3,1} & a_{3,2} & \cdots & 0 \\ \cdots \\ a_{k,0} & a_{k,1} & a_{k,2} & \cdots & a_{k,k-1} \end{bmatrix},\hspace{4mm}
	B:=	\begin{bmatrix} b_{1,0} & 0 & 0 & \cdots & 0 \\ b_{2,0} & b_{2,1} & 0 & \cdots & 0 \\ b_{3,0} & b_{3,1} & b_{3,2} & \cdots & 0 \\ \cdots \\ b_{k,0} & b_{k,1} & b_{k,2} & \cdots & b_{k,k-1} \end{bmatrix},
	\end{align*}
then $AB=BA=I$, where $I$ is the $k\times k$ identity matrix. 
\end{proposition}
\begin{proof}
	Using the representations from (\ref{akj1}) and (\ref{bkj}) and then applying Leibniz Rule for derivatives, we get
	\begin{align*}
		\sum_{j=0}^{k-\ell} a_{k+1,j+\ell} b_{j+\ell+1,\ell} &= \sum_{j=0}^{k-\ell} \binom{k}{j+\ell}\lim_{z\to1}\frac{d^{k-j-\ell}}{dz^{k-j-\ell}}\left(\frac{1}{\Gamma(z)}\right) \binom{j+\ell}{\ell}\lim_{z\to1}\frac{d^{j}}{dz^{j}}\Gamma(z) \\
		&= \binom{k}{\ell} \lim_{z\to1} \sum_{j=0}^{k-\ell} \binom{k-\ell}{j}\frac{d^{k-\ell-j}}{dz^{k-\ell-j}}\left(\frac{1}{\Gamma(z)}\right) \frac{d^{j}}{dz^{j}}\Gamma(z) \\
		&= \binom{k}{\ell} \lim_{z\to1} \frac{d^{k-\ell}}{dz^{k-\ell}}\left(\frac{1}{\Gamma(z)}\Gamma(z)\right) \\
		&= 0,
	\end{align*}
which proves \eqref{ab}. The proof of \eqref{ba} is almost similar, and hence omitted.
\end{proof}

In Theorem \ref{Gen3.4}, we expressed an infinite sum of certain integrals in terms of the function $\mathscr{B}_j(w)$. In what follows, we ``invert'' this relation using Ishibashi polynomials.
\begin{corollary}\label{inverted}
	Let $\mathscr{B}_j(w)$ and $S_k(t)$ be defined in \eqref{Bjw} and \eqref{Skt} respectively. Then
	\begin{align}\label{ABrelation}
	\mathscr{B}_k(w)	= 4(-1)^{k-1}\sum_{m=1}^{\infty}\int_{0}^{\infty}\frac{t\cos(wt)S_{k+1}(t)}{t^2+(2\pi m)^2}\, dt.
	\end{align}
\end{corollary}
\begin{proof}
	Define
	\begin{align*}
		A_j(w) := \sum_{m=1}^{\infty}\int_{0}^{\infty}\frac{u\cos(u)\log^j(u/w)}{u^2+(2\pi mw)^2}\, du = \sum_{m=1}^{\infty}\int_{0}^{\infty}\frac{t\cos(wt)\log^j(t)}{t^2+(2\pi m)^2}\, dt.
	\end{align*}
	
	Using (\ref{Skt}), we get
	\begin{align}\label{qwerty}
		\sum_{j=0}^{k}a_{k+1, j}A_j(w) = \sum_{m=1}^{\infty}\int_{0}^{\infty}\frac{t\cos(wt)\sum_{j=0}^{k}a_{k+1, j}\log^{j}(t)}{t^2+(2\pi m)^2}\, dt = \sum_{m=1}^{\infty}\int_{0}^{\infty}\frac{t\cos(wt)S_{k+1}(t)}{t^2+(2\pi m)^2}\, dt.
	\end{align}
	Using the definition of $A_j$ and (\ref{Gen3.4_eqn}), we can write
	\begin{align*}
		4\sum_{j=0}^{k}a_{k+1, j}A_j(w) &= \sum_{j=0}^{k}a_{k+1, j} \sum_{\ell=0}^{j} (-1)^{\ell-1} b_{j+1,\ell} \mathscr{B}_{\ell}(w) \nonumber\\&= \sum_{\ell=0}^{k}\sum_{j=\ell}^{k} a_{k+1, j} (-1)^{\ell-1} b_{j+1,\ell}  \mathscr{B}_{\ell}(w) \nonumber\\ &= \sum_{\ell=0}^{k}\sum_{j=0}^{k-\ell} a_{k+1, j+\ell} (-1)^{\ell-1} b_{j+\ell+1,\ell} \mathscr{B}_{\ell}(w)\nonumber\\
		&=\sum_{\ell=0}^{k}(-1)^{\ell-1}\mathscr{B}_{\ell}(w)\sum_{j=0}^{k-\ell} a_{k+1, j+\ell} b_{j+\ell+1,\ell}. 
	\end{align*}
	Separating out the $\ell=k$ term, we find that
	\begin{align*}
		4\sum_{j=0}^{k}a_{k+1, j}A_j(w) &= (-1)^{k-1}\mathscr{B}_{k}(w) a_{k+1, k} b_{k+1,k} + \sum_{\ell=0}^{k-1}(-1)^{\ell-1}\mathscr{B}_{\ell}(w)\sum_{j=0}^{k-\ell} a_{k+1, j+\ell} b_{j+\ell+1,\ell} \nonumber\\ &= (-1)^{k-1}\mathscr{B}_{k}(w),
	\end{align*}
	where, in the last step, we used Proposition (\ref{Propos1}) and the fact $a_{k+1,k}=b_{k+1,k}=1$.
	Comparing the above equation with (\ref{qwerty}) gives the required result.
\end{proof}

\begin{corollary}\label{ldsi}
For $k\in\mathbb{N}\cup\{0\}$ and $w>0$,	
	\begin{align}\label{limit derivative interchange}
		&\lim_{z\to0}\frac{d^k}{dz^k}\left(\sum_{m=1}^{\infty}\int_{0}^{\infty}\left(\frac{1}{(v-iw)^{2z+1}}+\frac{1}{(v+iw)^{2z+1}}\right)\cos(2\pi mv)\, dv\right)\nonumber\\ &= (-2)^k \sum_{m=1}^{\infty}\int_{0}^{\infty}\left(\frac{\log^k(v-iw)}{v-iw}+\frac{\log^k(v+iw)}{v+iw}\right)\cos(2\pi mv)\, dv + \frac{(-2)^{k-2}}{iw} \left\{\log^k(-iw)-\log^k(iw)\right\}.
	\end{align}
\end{corollary}
\begin{proof}
	We first establish the result for $k=0$. This requires proving 
	\begin{align}\label{tbp}
	&\lim_{z\to0}\sum_{m=1}^{\infty}\int_{0}^{\infty}\left(\frac{1}{(v-iw)^{2z+1}}+\frac{1}{(v+iw)^{2z+1}}\right)\cos(2\pi mv)\, dv 
	\nonumber\\ &=  \sum_{m=1}^{\infty}\int_{0}^{\infty}\left(\frac{1}{v-iw}+\frac{1}{v+iw}\right)\cos(2\pi mv)\, dv.
	\end{align}
	One can use results from analysis to justify the interchange of limit and summation as well as that of limit and integration. We, however, do this indirectly by employing some already known results. To that end, we use Theorem 1.7 from \cite{AK} which states that for $w>0$\footnote{The result actually holds for Re$(w)>0$.} and Re$(z)>0$,
	\begin{align}\label{Thm 1.7 CA}
	&\sum_{n=1}^\infty\int_0^\infty\left(\frac{1}{(v-iw)^{2z+1}}+\frac{1}{(v+iw)^{2z+1}}\right)\cos(2\pi nv)\ dv\nonumber\\
	&=\frac{1}{2}\left\{\zeta(1+2z,iw)+\zeta(1+2z,-iw)-\frac{\cos(\pi z)}{zw^{2z}}\right\}.
	\end{align}
	Also, from \cite[ Equation (2.24)]{AK},
	\begin{align}\label{beforelimit}
		\lim_{z\to0}\left(\zeta(1+2z,iw)+\zeta(1+2z,-iw)-\frac{\cos(\pi z)}{zw^{2z}}\right)&=-\psi(iw)-\psi(-iw)+2\log(w).
	\end{align}
From \eqref{Thm 1.7 CA} and \eqref{beforelimit}, we see that the left-hand side of \eqref{tbp} becomes
	\begin{align}\label{tbp equivalent}
\lim_{z\to0}\sum_{m=1}^\infty\int_0^\infty\left(\frac{1}{(v-iw)^{2z+1}}+\frac{1}{(v+iw)^{2z+1}}\right)\cos(2\pi mv)\ dv=\log(w)-\frac{1}{2}\left(\psi(iw)+\psi(-iw)\right).
\end{align}
Equation \eqref{tbp} now follows from \eqref{tbp equivalent} and Corollary \ref{nagoya result k=0}.

We now prove \eqref{limit derivative interchange} for $k\in\mathbb{N}$. 
	Using the fact that $t/(t^2+4\pi^2m^2) = \int_{0}^{\infty}e^{-vt}\cos(2\pi m v)\, dv$ in (\ref{qwerty}) and interchanging the order of integration in the second step using Fubini's theorem, we get
	\begin{align*}
		\sum_{j=0}^{k}a_{k+1, j}A_j(w) &= \sum_{m=1}^{\infty}\int_{0}^{\infty}S_{k+1}(t)\cos(wt)\int_{0}^{\infty}e^{-vt}\cos(2\pi mv)\, dv\, dt\\ &=\sum_{m=1}^{\infty}\int_{0}^{\infty}\left(\int_{0}^{\infty}S_{k+1}(t)\cos(wt)e^{-vt}\, dt\right)\cos(2\pi mv)\, dv\\ &=\frac{1}{2}\sum_{m=1}^{\infty}\int_{0}^{\infty}\left(\int_{0}^{\infty}S_{k+1}(t)e^{-(v-iw)t}\, dt+\int_{0}^{\infty}S_{k+1}(t)e^{-(v+iw)t}\, dt\right)\cos(2\pi mv)\, dv.
	\end{align*}
	Now Ishibashi \cite[Equation (2.11)]{ishibashi} has shown that for Re$(x)>0$,
	\begin{equation}\label{ishibashi 2.11}
		\int_{0}^{\infty} S_k(t) e^{-xt}\, dt = (-1)^{k+1}\frac{\log^{k-1}(x)}{x}.
	\end{equation}
Thus,
	\begin{align*}
		\sum_{j=0}^{k}a_{k+1, j}A_j(w) = \frac{(-1)^k}{2}\sum_{m=1}^{\infty}\int_{0}^{\infty}\left(\frac{\log^k(v-iw)}{v-iw}+\frac{\log^k(v+iw)}{v+iw}\right)\cos(2\pi mv)\, dv.
	\end{align*}
	From (\ref{ABrelation}) and (\ref{qwerty}), we can write
	\begin{align*}
		\mathscr{B}_k(w) = 4(-1)^{k-1}\sum_{j=0}^{k}a_{k+1, j}A_j(w).
	\end{align*}
	Therefore,
	\begin{align}\label{Cor2RHS}
		\mathscr{B}_k(w) = -2 \sum_{m=1}^{\infty}\int_{0}^{\infty}\left(\frac{\log^k(v-iw)}{v-iw}+\frac{\log^k(v+iw)}{v+iw}\right)\cos(2\pi mv)\, dv.
	\end{align}
	
	Now, from (\ref{psiExp}) and \eqref{Thm 1.7 CA},
		\begin{align*}
		-(-2)^k \mathscr{B}_k(w)
		&=2\lim_{z\to0}\frac{d^k}{dz^k}\left(\sum_{m=1}^{\infty}\int_{0}^{\infty}\left(\frac{1}{(v-iw)^{2z+1}}+\frac{1}{(v+iw)^{2z+1}}\right)\cos(2\pi mv)\, dv\right)+\lim_{z\to0}\frac{d^k}{dz^k}\left(\frac{\sin(\pi z)}{w^{2z+1}}\right)\\
		&=2\lim_{z\to0}\frac{d^k}{dz^k}\left(\sum_{m=1}^{\infty}\int_{0}^{\infty}\left(\frac{1}{(v-iw)^{2z+1}}+\frac{1}{(v+iw)^{2z+1}}\right)\cos(2\pi mv)\, dv\right) \\ &\quad\quad\quad+ \frac{(-2)^k}{2iw} \left\{\log^k(-iw)-\log^k(iw)\right\},
	\end{align*}
	where we used (\ref{abc10}) in the last step. The desired result now follows from (\ref{Cor2RHS}) and the above equation.
	
\end{proof}

\section{Proof of the asymptotic expansion of the Lambert series of $\log^k(n)$ }\label{proof asymptotic}
Theorem \ref{lamb_logk_asymp thm} is proved here. We start with a lemma.
	\begin{lemma}\label{gamma-stirling}
	For $n,m\in\mathbb{N}\cup\{0\}$, we have
	\begin{align}\label{gamma}
		\Gamma^{(n)}(m+1) = (-1)^m n! \sum_{\ell=0}^{n} \frac{(-1)^\ell}{(n-\ell)!} \Gamma^{(n-\ell)}(1)\, s(m+1,\ell+1),
	\end{align}
	where $s(j,k)$ denote the Stirling number of the first kind.
\end{lemma}
\begin{proof}
	The functional equation of the Gamma function implies that for $j\in\mathbb{N}\cup\{0\}$,
	\begin{align*}
		\Gamma(a+1) = [a]_j \Gamma(a-j+1),
	\end{align*}
	where $[a]_j:=a(a-1)\cdots (a-j+1)$. Differentiate both sides with respect to $a$ and use Leibniz rule to get
	\begin{align}\label{leibniz after}
		\Gamma^{(n)}(a+1) = \sum_{\ell=0}^{n} \binom{n}{\ell} \Gamma^{(n-\ell)}(a-j+1) \sum_{k=\ell}^{j} \frac{k!}{(k-\ell)!}\, s(j,k)\, a^{k-\ell},
	\end{align}
	where we used the identity
	\begin{align*}
	\frac{d^{\ell}}{da^{\ell}}[a]_j=\sum_{k=\ell}^{j}s(j,k)\frac{k!}{(k-\ell)!}a^{k-\ell},
	\end{align*}
	which, in turn, can be easily derived from the well-known formula \cite[p.~213, Equation 5e]{comtet}
	\begin{align}\label{generating Stirling}
	\sum_{k=0}^{j} s(j,k) a^k = [a]_j.
	\end{align}
	Now let $a=j=m$ in \eqref{leibniz after} to get
	\begin{align*}
		\Gamma^{(n)}(m+1) = \sum_{\ell=0}^{n} \frac{n!}{(n-\ell)!} \Gamma^{(n-\ell)}(1) \sum_{k=\ell}^{m} \binom{k}{\ell} \, s(m,k)\, m^{k-\ell}.
	\end{align*}
	To complete the proof of \eqref{gamma}, we need only show that
	\begin{align}\label{gammabtwn}
		\sum_{k=\ell}^{m} \binom{k}{\ell} \, s(m,k)\, m^{k-\ell} = (-1)^{m+\ell}\, s(m+1,\ell+1).
	\end{align}
	To that end, replace $a, j$ and $k$ in \eqref{generating Stirling} by $-x, m+1$ and $\ell+1$ respectively, observe that for $m+1>0$, we have $s(m+1,0)=0$, and simplify so as to have
	\begin{align*}
		\sum_{\ell=0}^{m} (-1)^{m+\ell} s(m+1,\ell+1) x^\ell  = (x+1)_m,
	\end{align*}
	where $(a)_n$ is defined in \eqref{rising} whereas using binomial theorem, we see that
	\begin{align*}
		\sum_{\ell=0}^{m} \left(\sum_{k=\ell}^{m} \binom{k}{\ell} \, s(m,k)\, m^{k-\ell}\right) x^\ell &= \sum_{k=0}^{m} s(m,k) m^k \sum_{\ell=0}^{k} \binom{k}{\ell} \left(\frac{x}{m}\right)^\ell \\
		&= \sum_{k=0}^{m} s(m,k) (x+m)^k \\
		&= (x+1)_m,
	\end{align*}
	using \eqref{generating Stirling} again. This proves \eqref{gammabtwn} and hence completes the proof.
\end{proof}

	\begin{proof}[Theorem \textup{\ref{lamb_logk_asymp thm}}][]
	From \cite[Proposition 3]{coffey}, for $j\in\mathbb{N}\cup\{0\}$ and  $w\in\mathbb{C}\backslash\{x:x\in\mathbb{R},x\leq0\}$, as $w\to\infty$,
	\begin{align*}
		\psi_{j}(w)-\frac{\log^{j+1}(w)}{j+1}+\frac{\log^{j}(w)}{2w} \sim \sum_{\ell=1}^{\infty} \frac{B_{2\ell}}{(2\ell)!}w^{-2\ell} \sum_{\beta=0}^{j} \binom{j}{\beta}\beta!\, s(2\ell,\beta+1)\log^{j-\beta}(w).
	\end{align*}
	Thus, using \eqref{Bjw}, as $w\to\infty$, $\textup{Re}(w)>0$, we have
	\begin{align}\label{Bjw asymptotic}
		\mathscr{B}_j(w) 
		&\sim \sum_{\ell=1}^{\infty} \frac{(-1)^{\ell}B_{2\ell}}{(2\ell)!}w^{-2\ell} \sum_{\beta=0}^{j} \binom{j}{\beta}\beta!\, s(2\ell,\beta+1)\left[\log^{j-\beta}(iw)+\log^{j-\beta}(-iw)\right].
	\end{align}
	We need to find the asymptotic expansion of the second sum on the right-hand side of (\ref{lamb_logk_eqn}). Let
	\begin{align*}
	S_k(y):=\sum_{n=0}^{k} &\binom{k}{n} \log^{k-n}\left(\frac{1}{y}\right) \sum_{j=0}^{n} (-1)^{j-1} \binom{n}{j} \Gamma^{(n-j)}(1) \sum_{m=1}^{\infty} \mathscr{B}_j\left(\frac{2\pi m}{y}\right).
	\end{align*}
	Now use \eqref{Bjw asymptotic} with $w=2\pi m/y$ and then interchange the order of summations so that as $y\to0$,
	\begin{align}\label{multisum01}
	S_k(y)
&\sim \sum_{m=1}^{\infty} \sum_{\ell=1}^{\infty} \frac{(-1)^{\ell}B_{2\ell}}{(2\ell)!}\left(\frac{y}{2\pi m}\right)^{2\ell} \sum_{n=0}^{k} \binom{k}{n} \log^{k-n}\left(\frac{1}{y}\right) \sum_{j=0}^{n} (-1)^{j-1} \binom{n}{j} \Gamma^{(n-j)}(1) \nonumber\\&\quad\quad\times\sum_{\beta=0}^{j} \binom{j}{\beta}\beta!\, s(2\ell,\beta+1)\left[\log^{j-\beta}\left(\frac{2\pi im}{y}\right)+\log^{j-\beta}\left(\frac{-2\pi im}{y}\right)\right].
	\end{align}
	Now, we evaluate the double sum over $j$ and $\beta$  by first replacing $\beta$ by $j-\beta$, then interchanging the order of summation, and then replacing $j$ by $j+\beta$ to get,
	\begin{align*}
		&\sum_{j=0}^{n} (-1)^{j-1} \binom{n}{j} \Gamma^{(n-j)}(1) \sum_{\beta=0}^{j} \binom{j}{\beta}\beta!\, s(2\ell,\beta+1)\left[\log^{j-\beta}\left(\frac{2\pi im}{y}\right)+\log^{j-\beta}\left(\frac{-2\pi im}{y}\right)\right] \\
		&= \sum_{\beta=0}^{n} \frac{n!}{\beta!} (-1)^{\beta-1} \left[\log^{\beta}\left(\frac{2\pi im}{y}\right)+\log^{\beta}\left(\frac{-2\pi im}{y}\right)\right] \sum_{j=0}^{n-\beta} \frac{(-1)^j}{(n-\beta-j)!} \Gamma^{(n-\beta-j)}(1)\, s(2\ell,j+1) \\
		&= \sum_{\beta=0}^{n} \binom{n}{\beta} \left[\log^{\beta}\left(\frac{y}{2\pi im}\right)+\log^{\beta}\left(\frac{y}{-2\pi im}\right)\right] \Gamma^{(n-\beta)}(2\ell),
	\end{align*}
	where, in the last step, we invoked Lemma \ref{gamma-stirling}.
Substituting this expression in (\ref{multisum01}) gives
	\begin{align}\label{multisum02}
		S_k(y)&\sim \sum_{m=1}^{\infty} \sum_{\ell=1}^{\infty} \frac{(-1)^{\ell}B_{2\ell}}{(2\ell)!}\left(\frac{y}{2\pi m}\right)^{2\ell} \sum_{n=0}^{k} \binom{k}{n} \log^{k-n}\left(\frac{1}{y}\right)\nonumber\\
		&\quad\times  \sum_{\beta=0}^{n} \binom{n}{\beta} \left[\log^{\beta}\left(\frac{y}{2\pi im}\right)+\log^{\beta}\left(\frac{y}{-2\pi im}\right)\right] \Gamma^{(n-\beta)}(2\ell).
	\end{align}
	Next, we evaluate the double sum over $n$ and $\beta$ by first replacing $\beta$ by $n-\beta$, then $n$ by $k-n$, and then interchanging the order of summation. This results in
	\begin{align*}
		&\sum_{n=0}^{k} \binom{k}{n} \log^{k-n}\left(\frac{1}{y}\right) \sum_{\beta=0}^{n} \binom{n}{\beta} \left[\log^{\beta}\left(\frac{y}{2\pi im}\right)+\log^{\beta}\left(\frac{y}{-2\pi im}\right)\right] \Gamma^{(n-\beta)}(2\ell) \\
		&= \sum_{\beta=0}^{k} \binom{k}{\beta} \Gamma^{(\beta)}(2\ell) \sum_{n=0}^{k-\beta} \binom{k-\beta}{n} \log^{n}\left(\frac{1}{y}\right) \left[\log^{k-\beta-n}\left(\frac{y}{2\pi im}\right)+\log^{k-\beta-n}\left(\frac{y}{-2\pi im}\right)\right] \\&= \sum_{\beta=0}^{k} \binom{k}{\beta} \Gamma^{(\beta)}(2\ell) \left[\log^{k-\beta}\left(\frac{1}{2\pi im}\right)+\log^{k-\beta}\left(\frac{1}{-2\pi im}\right)\right],
	\end{align*}
	where, in the last step, we used the binomial theorem twice. Now, using the above result and interchanging the order of summation, (\ref{multisum02}) becomes,
	\begin{align}\label{multisum03}
		S_k(y)
		&\sim  \sum_{\ell=1}^{\infty} \frac{(-1)^{\ell}B_{2\ell}}{(2\ell)!} y^{2\ell} \sum_{m=1}^{\infty} \left(\frac{1}{2\pi m}\right)^{2\ell} \sum_{\beta=0}^{k} \binom{k}{\beta} \Gamma^{(\beta)}(2\ell) \left[\log^{k-\beta}\left(\frac{1}{2\pi im}\right)+\log^{k-\beta}\left(\frac{1}{-2\pi im}\right)\right].
	\end{align}
	Lastly, we show that for $\ell\in\mathbb{N}$, the inner double sum in \eqref{multisum03} can be greatly simplified, that is, 
	\begin{align}\label{6.6}
	(-1)^\ell \sum_{m=1}^{\infty} \left(\frac{1}{2\pi m}\right)^{2\ell} \sum_{\beta=0}^{k} \binom{k}{\beta} \Gamma^{(\beta)}(2\ell) \left[ \log^{k-\beta}\left(\frac{1}{2\pi im}\right) + \log^{k-\beta}\left(\frac{-1}{2\pi im}\right)\right]=(-1)^k \zeta^{(k)}(1-2\ell).
	\end{align}
	To that end, from \cite[Theorem 1]{ApostolZeta}, we know
	\begin{align*}
		(-1)^k \zeta^{(k)}(1-s) &= \sum_{\alpha=0}^{k} \binom{k}{\alpha} \left[(2\pi i)^{-s} \log^{k-\alpha}\left(\frac{1}{2\pi i}\right) + (-2\pi i)^{-s} \log^{k-\alpha}\left(\frac{-1}{2\pi i}\right)\right] \left\{\Gamma(s)\zeta(s)\right\}^{(\alpha)},
	\end{align*}
	where the differentiation is with respect to $s$. Replacing $\alpha$ by $k-\alpha$ in the first step and then applying Leibniz Rule  in the second, we see that
	\begin{align*}
		(-1)^k &\zeta^{(k)}(1-s) = \sum_{\alpha=0}^{k} \binom{k}{\alpha} \left[(2\pi i)^{-s} \log^{\alpha}\left(\frac{1}{2\pi i}\right) + (-2\pi i)^{-s} \log^{\alpha}\left(\frac{-1}{2\pi i}\right)\right] \left\{\Gamma(s)\zeta(s)\right\}^{(k-\alpha)}\\ &= \sum_{\alpha=0}^{k} \binom{k}{\alpha} \left[(2\pi i)^{-s} \log^{\alpha}\left(\frac{1}{2\pi i}\right) + (-2\pi i)^{-s} \log^{\alpha}\left(\frac{-1}{2\pi i}\right)\right] \sum_{\beta=0}^{k-\alpha} \binom{k-\alpha}{\beta} \Gamma^{(\beta)}(s) \zeta^{(k-\alpha-\beta)}(s).
	\end{align*}
	Taking $s=2\ell$, interchanging the order of summation, and then using the fact   $\zeta^{(n)}(s)=\sum_{m=1}^{\infty}\log^n\left(\frac{1}{m}\right)m^{-s}$ (valid for Re$(s)>1$) with $n=k-\alpha-\beta$ and $s=2\ell$,  we get
	\begin{align*}
		(-1)^k \zeta^{(k)}(1-2\ell) 
		&= \frac{(-1)^\ell}{(2\pi)^{2\ell}} \sum_{\beta=0}^{k} \binom{k}{\beta} \Gamma^{(\beta)}(2\ell)\nonumber\\
		&\quad\times \sum_{\alpha=0}^{k-\beta} \binom{k-\beta}{\alpha} \left[ \log^{\alpha}\left(\frac{1}{2\pi i}\right) + \log^{\alpha}\left(\frac{-1}{2\pi i}\right)\right] \sum_{m=1}^{\infty} \frac{\log^{k-\alpha-\beta}(1/m)}{m^{2\ell}}\nonumber\\
	&= (-1)^\ell \sum_{m=1}^{\infty} \left(\frac{1}{2\pi m}\right)^{2\ell} \sum_{\beta=0}^{k} \binom{k}{\beta} \Gamma^{(\beta)}(2\ell) \\&\quad\quad\quad\quad\times \sum_{\alpha=0}^{k-\beta} \binom{k-\beta}{\alpha} \left[ \log^{\alpha}\left(\frac{1}{2\pi i}\right) + \log^{\alpha}\left(\frac{-1}{2\pi i}\right)\right] \log^{k-\alpha-\beta}\left(\frac{1}{m}\right),
	\end{align*}
	which is nothing but \eqref{6.6} as can be seen by employing the binomial theorem twice. Putting the above result in (\ref{multisum03}) leads to
	\begin{align*}
		S_k(y)\sim \sum_{\ell=1}^{\infty} \frac{B_{2\ell}}{(2\ell)!} y^{2\ell} (-1)^k \zeta^{(k)}(1-2\ell).
	\end{align*}
	Use above result with (\ref{lamb_logk_eqn}) to obtain (\ref{lamb_logk_asymp}).
\end{proof}

\section{Asymptotic estimate of the  moments of the derivatives of the Riemann zeta function}\label{results on moments}

A fruitful consequence of Theorem \ref{lamb_logk} was that it readily led us to the asymptotic expansion of the Lambert series $\sum_{n=1}^{\infty}\frac{\log^{k}(n)}{e^{ny}-1}$ as $y\to0$. This result, in turn, has an application which is proved next.
\begin{proof}[Theorem \textup{\ref{kmoments}}][]
We first connect $\int\limits_{0}^{\infty}\zeta\left(\frac{1}{2}-it\right)\zeta^{(k)}\left(\frac{1}{2}+it\right)e^{-\delta t}\, dt$ with $\sum\limits_{n=1}^{\infty}\frac{\log^k(n)}{\exp\left(2 \pi i n e^{-i\d}\right)-1}$ and then invoke Theorem \ref{lamb_logk_asymp thm}.
	For $c=\textup{Re}(s)>1$ and Re$(w)>0$, we know \cite[p.~18, Equation (2.4.1)]{titch} that
	\begin{align*}
		\frac{1}{e^w-1} = \frac{1}{2\pi i} \int\limits_{(c)}\Gamma(s)\zeta(s)w^{-s}\, ds.
	\end{align*}
	Therefore, for $\textup{Re}(y)>0$,
	\begin{align}\label{logkInt}
		\sum_{n=1}^{\infty} \frac{\log^k(n)}{e^{ny}-1} = \frac{1}{2\pi i} \int\limits_{(c)}\sum_{n=1}^{\infty} \frac{\log^k(n)}{n^s}\Gamma(s)\zeta(s)y^{-s}\, ds = \frac{(-1)^k}{2\pi i} \int\limits_{(c)}\Gamma(s)\zeta(s)\zeta^{(k)}(s)y^{-s}\, ds.
	\end{align}
	Next, we shift the line of integration to Re$(s)=1/2$. In the shifting process, one encounters the $k+2$ order pole of the integrand  at $s=1$. By Cauchy's residue theorem applied to the rectangular contour with sides $\left[c -iT, c+iT \right],  \left[c+iT, {1\over 2} + iT \right], \left[{1\over 2} + iT, {1\over 2}-iT \right]$ and $ \left[{1\over 2}-iT, c-iT \right] $, where $T>0$, and the fact that the integrals along the horizontal line segments tend to zero as $T \to \infty$ (because of \eqref{strivert}), we obtain
	\begin{align}\label{Cauchythmdnlogkn}
		{1\over 2\pi i}\int\limits_{(c)}\Gamma(s) \z(s)\z^{(k)}(s)y^{-s}ds={1\over 2\pi i}\int\limits_{({1\over 2})}\Gamma(s) \z(s)\z^{(k)}(s)y^{-s}ds+{\Res_{s=1}}\left(\Gamma(s) \z(s)\z^{(k)}(s) y^{-s}\right),
	\end{align}
	We now compute the residue as follows. From the Laurent series expansions \eqref{laurent1}, \eqref{laurent2} with $a=s-1$, and 
	\begin{align*}
		\zeta^{(k)}(s) &= \frac{(-1)^k k!}{(s-1)^{k+1}} + \sum_{m=0}^{\infty} \frac{(-1)^{m+k} \gamma_{m+k}}{m!} (s-1)^m,
	\end{align*}
	which, in turn, follows upon differentiating both sides of \eqref{hurwitzlaurent} $k$ times with respect to $s$ and then letting $w=1$, 
 we see that the residue, that is, the coefficient of $1/(s-1)$ in the Laurent series expansion of $\Gamma(s) \z(s)\z^{(k)}(s) y^{-s}$ is
	\begin{align}\label{residue}
		\frac{(-1)^k}{y} \left\{\gamma_k + k! \sum_{p=-1}^{k} \frac{c_p}{(k-p)!}\log^{k-p}\left(\frac{1}{y}\right)\right\}.
	\end{align}
From \eqref{logkInt}, (\ref{Cauchythmdnlogkn}) and  \eqref{residue} with $y=2\pi ie^{-i\delta}$, $0<\textup{Re}(\delta)<\pi$,
	\begin{align*}
		\sum_{n=1}^{\infty} \frac{\log^k(n)}{\exp(2\pi ine^{-i\delta})-1} &= \frac{(-1)^k}{2\pi i} \int\limits_{({1\over 2})}\Gamma(s)\zeta(s)\zeta^{(k)}(s)(2\pi ie^{-i\delta})^{-s}\, ds \\&\quad+ \frac{e^{i\delta}}{2\pi i} \left\{\gamma_k + k! \sum_{p=-1}^{k} \frac{c_p}{(k-p)!}\log^{k-p}\left(\frac{e^{i\delta}}{2\pi i}\right)\right\}.
	\end{align*}
	Multiplying both sides by $(-1)^k2\pi e^{-i\delta/2}$ and using (\ref{zetaFunctionaleqn}) with $s$ replaced by $1-s$, we get
	\begin{align}\label{equationzeta1}
		{e^{-{i\d\over 2}}\over 2 i}\int\limits_{(\frac{1}{2})} \frac{\zeta(1-s) \z^{(k)}(s)}{\cos\left({\pi s\over 2}\right)} e^{-is\left({\pi\over 2}-\d \right)} \, ds&=(-1)^k2\pi e^{-i\delta/2}\sum_{n=1}^{\infty} \frac{\log^k(n)}{\exp(2\pi ine^{-i\delta})-1}\nonumber\\
		&\quad+ (-1)^k i e^{i\delta/2} \left\{\gamma_k + k! \sum_{p=-1}^{k} \frac{c_p}{(k-p)!}\log^{k-p}\left(\frac{e^{i\delta}}{2\pi i}\right)\right\}.
	\end{align}
	Now employ the change of variable $s={1\over 2}+it$  in the integral on
	the left-hand side of \eqref{equationzeta1} and subtract it from the left-hand side of 
\eqref{kmoments_eqn} to see that
	\begin{align}
		&\int_{0}^{\infty}\z\left({1\over 2}-it\right)\z^{(k)}\left({1\over 2}+it\right)e^{-\d t}dt-{e^{-{i\d\over 2}}\over 2i}\int_{\left( 1\over 2\right) }\frac{\z\left({1-s}\right)\z^{(k)}\left(s\right)}{\cos\left(\pi s \over 2 \right) }e^{-is \left({\pi\over 2}-\d \right)}ds\nonumber \\
		&=\int_{0}^{\infty}\z\left({1\over 2}-it\right)\z^{(k)}\left({1\over 2}+it\right)e^{-\d t}dt-\int_{0}^{\infty}\frac{\z\left({1\over 2}+it\right)\z^{(k)}\left({1\over 2}-it\right)}{\left( e^{{i\pi  \over 4 }+{\pi t\over 2}}  +e^{-{i\pi  \over 4 }-{\pi t\over 2}} \right)  }e^{-{i\pi  \over 4 }-{\pi t\over 2}+\d t}dt\nonumber \\
		& \qquad\qquad\qquad\qquad\qquad\qquad\qquad\qquad
		-\int_{0}^{\infty}\frac{\z\left({1\over 2}-it\right)\z^{(k)}\left({1\over 2}+it\right)}{\left( e^{{i\pi  \over 4 }-{\pi t\over 2}}  +e^{-{i\pi  \over 4 }+{\pi t\over 2}} \right)  }e^{-{i\pi  \over 4 }+{\pi t\over 2}-\d t}dt\nonumber \\
		&=\int_{0}^{\infty}\frac{\z\left({1\over 2}-it\right)\z^{(k)}\left({1\over 2}+it\right)}{\left( e^{{i\pi  \over 4 }-{\pi t\over 2}}  +e^{-{i\pi  \over 4 }+{\pi t\over 2}} \right)  }e^{{i\pi  \over 4 }-{\pi t\over 2}-\d t}dt
		-\int_{0}^{\infty}\frac{\z\left({1\over 2}+it\right)\z^{(k)}\left({1\over 2}-it\right)}{\left( e^{{i\pi  \over 4 }+{\pi t\over 2}}  +e^{-{i\pi  \over 4 }-{\pi t\over 2}} \right)  }e^{-{i\pi  \over 4 }-{\pi t\over 2}+\d t}dt.\label{Integrals split}
	\end{align}
	Since \cite[p. 127, Eq. 20]{gonek}
	\begin{align*}
		\z\left({1\over 2}-it\right)\ll |t|^{{1\over 4}+{\e \over 2}}\hspace{10pt}\text{and} \hspace{10pt}	\z^{(k)}\left({1\over 2}+it\right)\ll |t|^{{1\over 4}+{\e \over 2}},
	\end{align*}
we have 
	\begin{align*}
		\left|\frac{\z\left({1\over 2}-it\right)\z^{(k)}\left({1\over 2}+it\right)}{\left( e^{{i\pi  \over 4 }-{\pi t\over 2}}  +e^{-{i\pi  \over 4 }+{\pi t\over 2}}  \right) }e^{{i\pi  \over 4 }-{\pi t\over 2}-\d t}\right|\ll\frac{|t|^{{1\over 2}+\epsilon}e^{-\textup{Re}(\d) t-{\pi t \over 2}}}{e^{{\pi t \over 2}}-e^{-{\pi t \over 2}}}=\frac{|t|^{{1\over 2}+\epsilon}e^{(-\textup{Re}(\d)-\pi) t}}{1-e^{{-\pi t }}}.
	\end{align*}
	This shows that the first integral is analytic in $\textup{Re}(\d) >-\pi$ whereas the second is analytic in $\textup{Re}(\d) <\pi$. Consequently, both integrals of \eqref{Integrals split} are analytic in $\d$ in $|\textup{Re}(\d)|<\pi$.
	
It can be inferred from \eqref{equationzeta1} and the  above discussion that
	\begin{align}\label{defphi}
		\phi_k (\d)&:=\int_{0}^{\infty}\z\left({1\over 2}-it\right)\z^{(k)}\left({1\over 2}+it\right)e^{-\d t}dt-(-1)^k2\pi e^{-i\delta/2}\sum_{n=1}^{\infty} \frac{\log^k(n)}{\exp(2\pi ine^{-i\delta})-1}\nonumber\\
		&\quad\quad -(-1)^k i e^{i\delta/2} \left\{\gamma_k + k! \sum_{p=-1}^{k} \frac{c_p}{(k-p)!}\log^{k-p}\left(\frac{e^{i\delta}}{2\pi i}\right)\right\}
	\end{align}
	is an analytic function of $\d$ in $0<\textup{Re}(\delta)<\pi$ because of which $$\phi_k(\d)+(-1)^k i e^{i\delta/2} \left\{\gamma_k + k! \sum_{p=-1}^{k} \frac{c_p}{(k-p)!}\log^{k-p}\left(\frac{e^{i\delta}}{2\pi i}\right)\right\}$$ can be expressed as a power series in $\d$ for $0<\textup{Re}(\delta)<\pi$.
	
	We first derive the asymptotic expansion of $(-1)^k2\pi e^{-i\delta/2}\sum_{n=1}^{\infty} \frac{\log^k(n)}{\exp(2\pi ine^{-i\delta})-1}$ as $\d\to0$.
To that end, letting $y=2\pi i  (e^{-i\d}-1)$ in the asymptotic expansion of $\sum_{n=1}^{\infty} \frac{\log^k(n)}{e^{ny}-1}$ derived in Theorem \ref{lamb_logk_asymp thm}, we find that as $\d \to 0$ (within the region $0<\textup{Re}(\delta)<\pi$),
	\begin{align}\label{logAsm}
		&\sum_{n=1}^{\infty} \frac{\log^k(n)}{\exp(2\pi ine^{-i\delta})-1} = \sum_{n=1}^{\infty} \frac{\log^k(n)}{\exp(2\pi in(e^{-i\delta}-1))-1} \nonumber\\&\sim \frac{k!}{2\pi i  (e^{-i\d}-1)}\left\{\frac{\gamma_k}{k!}+\sum_{\ell=-1}^{k}\frac{c_{\ell}}{(k-\ell)!}\left(\log^{k-\ell}\left(\frac{1}{2\pi i  (e^{-i\d}-1)}\right)-\frac{2\pi i  (e^{-i\d}-1)}{2\pi}\Im(z_0^{k-\ell})\right)\right\}\nonumber\\
		&\quad+\sum_{\ell=1}^{\infty}\frac{B_{2\ell}}{(2\ell)!}\left(2\pi i  (e^{-i\d}-1)\right)^{2\ell-1}(-1)^k \zeta^{(k)}(1-2\ell).
	\end{align}
	Expanding $e^{-i\d}$ as a power series in $\d$, employing the binomial theorem and separating out the $j=k-\ell$ term, we see that 
	\small\begin{align*}
		&\log^{k-\ell}\left(\frac{1}{2\pi i  (e^{-i\d}-1)}\right)\nonumber\\
&=(-1)^{k-\ell}\left[\log(2\pi\d)+\log\left(1+\frac{i^3\d}{2!}-\frac{i^4\d^2}{3!}+\cdots\right)\right]^{k-\ell}
		\\&= (-1)^{k-\ell} \log^{k-\ell}(2\pi\d) + (-1)^{k-\ell} \sum_{j=0}^{k-\ell-1} \binom{k-\ell}{j} \log^j(2\pi\d) \log^{k-\ell-j}\left(1+\frac{i^3\d}{2!}-\frac{i^4\d^2}{3!}+\cdots\right) 
		\\&= (-1)^{k-\ell} \log^{k-\ell}(2\pi\d) + (-1)^{k-\ell} \sum_{j=0}^{k-\ell-1} \binom{k-\ell}{j} \log^j(2\pi\d) \left[\sum_{\mu=k-\ell-j}^{2m-1} a_\mu \delta^\mu + O(\delta^{2m})\right],
	\end{align*}
	\normalsize
	where, in the last step, we used the power series expansion of $\log^{j}(1+x)$ for $j\in\mathbb{N}$ with $a_\mu$ being explicit constants. Using the above expression and the fact that $c_0=0$, we find that 
	\begin{align}\label{logAsm 2}
		&\sum_{\ell=-1}^{k}\frac{c_{\ell}}{(k-\ell)!}\log^{k-\ell}\left(\frac{1}{2\pi i  (e^{-i\d}-1)}\right) \nonumber\\
		&= \frac{1}{(k+1)!} \log^{k+1}\left(\frac{1}{2\pi i  (e^{-i\d}-1)}\right) + \sum_{\ell=1}^{k}\frac{c_{\ell}}{(k-\ell)!}\log^{k-\ell}\left(\frac{1}{2\pi i  (e^{-i\d}-1)}\right) \nonumber\\&= \frac{(-1)^{k+1}}{(k+1)!} \left\{ \log^{k+1}(2\pi\d) + \sum_{j=0}^{k} \binom{k+1}{j} \log^j(2\pi\d) \left[\sum_{\mu=k+1-j}^{2m-1} a_\mu \delta^\mu + O(\delta^{2m})\right] \right\}  \nonumber\\&\quad+\sum_{\mu=0}^{2m-1}\sum_{j=0}^{k-1}b'_{\mu,j,k}\log^j(\delta)\delta^{\mu}+O\left(\delta^{2m}\log^{k-2}(\delta)\right)  \nonumber\\&= \frac{1}{(k+1)!}\log^{k+1}\left(\frac{1}{\delta}\right) +\sum_{\mu=0}^{2m-1}\sum_{j=0}^{k}a'_{\mu,j,k}\log^j(\delta)\delta^{\mu}+O\left(\delta^{2m}\log^k(\delta)\right).
	\end{align}
	Substituting\eqref{logAsm 2} in (\ref{logAsm}) and multiplying both sides of the resulting equation by $(-1)^k2\pi e^{-i\delta/2}$ results in
	\begin{align}\label{philogasym}
		&(-1)^k2\pi e^{-i\delta/2}\sum_{n=1}^{\infty} \frac{\log^k(n)}{\exp(2\pi ine^{-i\delta})-1} \nonumber\\ &\sim \frac{(-1)^k k!}{2 \sin(\delta/2)} \Bigg\{\frac{\gamma_k}{k!} +\frac{1}{(k+1)!}\log^{k+1}\left(\frac{1}{\delta}\right) +\sum_{\mu=0}^{2m-1}\sum_{j=0}^{k}a'_{\mu,j,k}\log^j(\delta)\delta^{\mu}+O\left(\delta^{2m}\log^k(\delta)\right)\nonumber\\&\quad\quad-i(e^{-i\delta}-1)\sum_{\ell=-1}^{k-1}\frac{c_{\ell}}{(k-\ell)!}\Im(z_0^{k-\ell})\Bigg\}+\sum_{\ell=1}^{\infty}\frac{B_{2\ell}}{(2\ell)!}(2\pi i  (e^{-i\d}-1))^{2\ell-1}(-1)^k \zeta^{(k)}(1-2\ell).
	\end{align}
	
	Consequently, from  \eqref{philogasym}, \eqref{defphi} and the discussion just below \eqref{defphi}, we arrive at  \eqref{kmoments_eqn} upon simplification which entails the use of the estimate 
	\begin{equation*}
		\frac{1}{\sin(\frac{\delta}{2})}=\frac{2}{\delta}+\sum_{n=1}^{m-1}r_n\delta^{2n-1}+O\left(\delta^{2m-1}\right)
	\end{equation*}
	as $\delta\to0$, $r_n$ being explicit constants. This completes the proof.
\end{proof}

	\begin{proof}[Corollary \textup{\ref{mkmoments}}][]
	Define
	\begin{align}\label{I_mkt}
		I_{m,k}:=\int_{0}^{\infty}\zeta^{(m)}\left(\frac{1}{2}-it\right)\zeta^{(k)}\left(\frac{1}{2}+it\right)e^{-\delta t}\, dt.
	\end{align}
	Let $s=\frac{1}{2}+it$. Then
	\begin{align*}
		I_{m,k}= \frac{e^{-i\delta/2}}{i} \int_{1\over2}^{\frac{1}{2}+i\infty} \zeta^{(m)}(1-s) \zeta^{(k)}(s) e^{i\delta s}\, ds.
	\end{align*}
	Performing integration by parts, we get
	\begin{align*}
		I_{m,k}= \frac{e^{-i\delta/2}}{i} \Bigg\{&\left[-\zeta^{(m-1)}(1-s) \zeta^{(k)}(s) e^{i\delta s}\right]_{1\over2}^{\frac{1}{2}+i\infty} \\&+ \int_{1\over2}^{\frac{1}{2}+i\infty} \zeta^{(m-1)}(1-s) \left(\zeta^{(k+1)}(s) e^{i\delta s} +i\delta \zeta^{(k)}(s) e^{i\delta s} \right)\, ds \Bigg\}.
	\end{align*}
	Using the fact $\lim_{s\to(\frac{1}{2}+i\infty)} \zeta^{(m-1)}(1-s) \zeta^{(k)}(s) e^{i\delta s} = 0$, we obtain
	\begin{align*}
		I_{m,k}&= \frac{e^{-i\delta/2}}{i} \left\{\zeta^{(m-1)}\left(\frac{1}{2}\right) \zeta^{(k)}\left(\frac{1}{2}\right) e^{i\delta/2}+ ie^{i\delta/2} \left[I_{m-1,k+1}+i\delta I_{m-1,k}\right] \right\} \\&= I_{m-1,k+1}+i\delta I_{m-1,k} -i \zeta^{(m-1)}\left(\frac{1}{2}\right) \zeta^{(k)}\left(\frac{1}{2}\right) .
	\end{align*}
	Using the above recurrence relation  $(m-1)$ times more, we see that
	\begin{align*}
		I_{m,k} &= \sum_{\alpha=0}^{m} \binom{m}{\alpha} (i\delta)^{m-\alpha}I_{0,k+\alpha} \\&\quad- i \sum_{\alpha=1}^{m} \zeta^{(m-\alpha)}\left(\frac{1}{2}\right) \sum_{\beta=0}^{\alpha-1} \binom{\alpha-1}{\beta} (i\delta)^{\beta} \zeta^{(k+\alpha-1-\beta)}\left(\frac{1}{2}\right).
	\end{align*}
	Now, use the definition in (\ref{I_mkt}) and Theorem \ref{kmoments} to arrive at
	\begin{align*}
		&\int_{0}^{\infty}\zeta^{(m)}\left(\frac{1}{2}-it\right)\zeta^{(k)}\left(\frac{1}{2}+it\right)e^{-\delta t}\, dt \\&\quad= \sum_{\alpha=0}^{m} \binom{m}{\alpha} (i\delta)^{m-\alpha} \left\{ \frac{(-1)^{k+\alpha}}{\delta(k+\alpha+1)}\log^{k+\alpha+1}\left(\frac{1}{\delta}\right) +\sum_{\mu=0}^{2n-1}\sum_{j=0}^{k+\alpha}b_{\mu,j}\log^j(\delta)\delta^{\mu-1}+O\left(\delta^{2n-1}\log^{k+\alpha}(\delta)\right) \right\} \\&\quad\quad- i \sum_{\alpha=1}^{m} \zeta^{(m-\alpha)}\left(\frac{1}{2}\right) \sum_{\beta=0}^{\alpha-1} \binom{\alpha-1}{\beta} (i\delta)^{\beta} \zeta^{(k+\alpha-1-\beta)}\left(\frac{1}{2}\right).
	\end{align*}
	Separating out the term corresponding to $\alpha=m$  yields the desired result. 
\end{proof}

\section{A generalization of Kloosterman's formula}\label{kf}

Kloosterman \cite{kloosterman} (see also \cite[pp.~24-25]{titch}) obtained the following result for $0<\textup{Re}(s)<1$:
\begin{align*}
\zeta(s)=-\frac{1}{\pi}\sin(\pi s)\int_{0}^{\infty}\left(\psi(x+1)-\log(x)\right)x^{-s}\, dx,
\end{align*}
which, upon replacement of $s$ by $1-s$ and followed by Mellin inversion,  can be written in a slightly general form, namely, for $|\arg(w)|<\pi$ and $0<c<1$,
\begin{align}\label{Kloosterman Mellin inversion}
\psi(w+1)-\log(w)=\frac{1}{2\pi i}\int_{(c)}\frac{-\pi\zeta(1-s)}{\sin(\pi s)}w^{-s}\, ds.
\end{align}
The analogue of \eqref{Kloosterman Mellin inversion} was derived in \cite[Theorem 3.3]{bdg_log} which was instrumental there in establishing Corollary \ref{Thm 3.4 of bdg_log}. 

In what follows, we generalize \eqref{Kloosterman Mellin inversion} as well as the aforementioned analogue in the setting of $\psi_k(w)$, where $k\in\mathbb{N}\cup\{0\}$. This generalization involves a function $G_{\ell}(w, s)$ which first occurred in a work of K\"{o}lbig, and is defined recursively by means of a difference differential equation as follows \cite[Equation (12)]{kolbig}:
\begin{align}\label{glws}
	G_0(w, s)&=1, G_1(w, s)=\psi(s)-\log(w),\nonumber\\
	G_j(w, s)&=\frac{d}{ds}G_{j-1}(w, s)+G_1(w, s)G_{j-1}(w, s)\hspace{5mm} (j>1).
\end{align}
\begin{theorem}\label{gen kloos thm}
Let $|\arg(w)|<\pi$ and let $a_{k,j}$ and $G_j(w, s)$ be defined in  \eqref{akj} and \eqref{glws} respectively. Then, for $0<c=\textup{Re}(s)<1$,
\begin{align}\label{gen kloos}
\psi_j(w+1)-\frac{\log^{j+1}(w)}{j+1}=\frac{(-1)^{j+1}}{2\pi i}\sum_{\ell=0}^{j}a_{j+1,\ell}\int_{(c)}\frac{\pi\zeta(1-s)}{\sin(\pi s)}G_{\ell}(w, s)w^{-s}\, ds.
\end{align} 
\end{theorem}
\begin{proof}
We first prove the result for $w>0$ and then extend it to $|\arg(w)|<\pi$ by analytic continuation.
From \eqref{psir} and \cite[Theorem 2]{ishibashi},
\begin{align}\label{a rep}
\psi_j(w)-\frac{\log^{j+1}(w)}{j+1}&=(-1)^j\int_{0}^{\infty}e^{-wt}\left(\frac{1}{t}-\frac{1}{1-e^{-t}}\right)S_{j+1}(t)\, dt\nonumber\\
&=(-1)^{j+1}\int_{0}^{\infty}e^{-wt}S_{j+1}(t)\, dt+(-1)^{j+1}\int_{0}^{\infty}e^{-wt}\left(\frac{1}{e^{t}-1}-\frac{1}{t}\right)S_{j+1}(t)\, dt\nonumber\\
&=-\frac{\log^{j}(w)}{w}+(-1)^{j+1}\sum_{\ell=0}^{j}a_{j+1,\ell}\int_{0}^{\infty}e^{-wt}\log^{\ell}(t)\left(\frac{1}{e^{t}-1}-\frac{1}{t}\right)\, dt,
\end{align}
where, in the last step, we used \eqref{ishibashi 2.11} and \eqref{Skt}. We now apply Parseval's formula \eqref{Parseval1} to the integral on the right-hand side of the above equation with $f(t)=\frac{1}{e^{t}-1}-\frac{1}{t}$ and $g(t)=e^{-wt}\log^{\ell}(t)$. Now for $0<\textup{Re}(s)<1$, it is well-known \cite[p.~23, Equation (2.7.1)]{titch} that
\begin{equation*}
	\int_0^{\infty}t^{s-1}f(t)\, dt=\Gamma(s)\zeta(s),
\end{equation*}
so that $F(1-s)=\Gamma(1-s)\zeta(1-s)$, for $0<\textup{Re}(	1-s)<1$.  Moreover, K\"{o}lbig \cite[Equation (11)]{kolbig} has shown that for Re$(s)>0$,
\begin{align*}
G(s):=\int_0^\infty t^{s-1}g(t)\, dt=\frac{\Gamma(s)}{w^s}G_{\ell}(w, s),
\end{align*}
where $G_{\ell}(w, s)$ is defined by \eqref{glws}. Therefore, by Parseval's formula, for $0<c=\textup{Re}(s)<1$,
\begin{align}\label{b rep}
\int_{0}^{\infty}e^{-wt}\log^{\ell}(t)\left(\frac{1}{e^{t}-1}-\frac{1}{t}\right)\, dt=\frac{1}{2\pi i}\int_{(c)}\frac{\pi\zeta(1-s)}{\sin(\pi s)}G_{\ell}(w, s)w^{-s}\, ds.
\end{align}
Equations \eqref{a rep}, \eqref{b rep} and an application of the functional equation \cite[Equation (8.3)]{dilcher} $\psi_j(w+1)=\psi_j(w)+\frac{1}{w}\log^{j}(w)$ lead us to \eqref{gen kloos}. This completes the proof for $w>0$. By analytic continuation, the result is easily seen to be valid for $|\arg(w)|<\pi$.
\end{proof}
\begin{corollary}
	Let $b_{k,j}$ be defined in \eqref{bkj}. Then, for $0<\textup{Re}(s)<1$ and $|\arg(w)|<\pi$,
\begin{align*}
	\sum_{j=0}^{k}b_{k+1,j}(-1)^{j+1}\left(\psi_j(w+1)-\frac{\log^{j+1}(w)}{j+1}\right)=\frac{1}{2\pi i}\int_{(c)}\frac{\pi\zeta(1-s)}{\sin(\pi s)}G_{k}(w, s)w^{-s}\, ds.
\end{align*}
\end{corollary}
\begin{proof}
We need to show $ \sum_{j=0}^{k}b_{k+1,j}C_j(w)=D_k(w)$, where
\begin{align*}
C_j(w):=(-1)^{j+1}\left(\psi_j(w+1)-\frac{\log^{j+1}(w)}{j+1}\right),\hspace{6mm}
D_k(w):=\frac{1}{2\pi i}\int_{(c)}\frac{\pi\zeta(1-s)}{\sin(\pi s)}G_{k}(w, s)w^{-s}\, ds.
\end{align*}
To that end, note that from Theorem \ref{gen kloos thm},
 \begin{align*}
 \sum_{j=0}^{k}b_{k+1,j}C_j(w)&=\sum_{j=0}^{k}b_{k+1,j}\sum_{\ell=0}^{j}a_{j+1, \ell}D_{\ell}(w)\\
 &=\sum_{\ell=0}^{k}D_{\ell}(w)\sum_{j=\ell}^kb_{k+1, j}a_{j+1, \ell} \\
  &=\sum_{\ell=0}^{k}D_{\ell}(w)\sum_{j=0}^{k-\ell}b_{k+1, j+\ell}a_{j+\ell+1, \ell} \\
  &=D_k(w),
 \end{align*}
as can be seen by using \eqref{ba} and the facts that $a_{k+1,k}=b_{k+1,k}=1$.
\end{proof}

\section{Taylor coefficients of the  Mittag-Leffler function $E_{2,b}(z)$ around $b=1$}\label{taylor}

Consider the special case $a=2$ of the Mittag-Leffler function $E_{a,b}(z)$ defined in \eqref{2varmldef}. We are interested in finding its Taylor coefficients  after expanding it as a power series around $b=1$. We first explain why one is likely to hit a cul-de-sac if one uses the definition of $E_{2,b}(z)$ and then devise a novel approach to circumvent the hurdle.

 Following the discussion after \eqref{2varmldef}, the term-wise differentiation with respect to $b$ yields
\begin{align}\label{ME another}
	\left.\frac{\partial^n}{\partial b^n}E_{2,b}(z)\right|_{b=1}=\sum_{k=0}^{\infty}z^k	\left.\frac{\partial^n}{\partial b^n}\frac{1}{\Gamma(2k+b)}\right|_{b=1}.
\end{align}
Now it is known, due to Arakawa and Kaneko \cite{arakawa-kaneko1} (see also \cite[Equation (1)]{sakata}) that
 \begin{align}\label{arka}
 \frac{e^{-\gamma x}}{\Gamma(1+x)}=\sum_{\nu=0}^{\infty}\lambda(\nu)x^\nu,	
 \end{align}
 where $\lambda(0)=1, \lambda(1)=0$, and for $\nu>1$,
 \begin{align}\label{lambda(n)}
 \lambda(\nu):=(-1)^{\nu}\sum_{k_1+\cdots+ k_r=\nu\atop{r\geq1, \forall k_i\geq2}}(-1)^r\prod_{j=1}^{r}\frac{(k_j-1)}{k_j!}\zeta(k_1,\cdots, k_r),
 \end{align}
where $\zeta(k_1,\cdots, k_r):=\displaystyle\sum_{0<m_1<\cdots<m_r}\frac{1}{m_1^{k_1}\cdots m_r^{k_r}}$ is the multiple zeta value (MZV). Thus, multiplying both sides of \eqref{arka} by $e^{\gamma x}$, expanding the exponential into a power series, and then letting $x=b-1$, we see that
\begin{align*}
	\frac{1}{\Gamma(b)}=\left(\sum_{\mu=0}^{\infty}\frac{\gamma^{\mu}(b-1)^\mu}{\mu!}\right)\left(\sum_{\nu=0}^{\infty}\lambda(\nu)(b-1)^\nu\right)=\sum_{\alpha=0}^{\infty}\tilde{\lambda}(\alpha)(b-1)^{\alpha},
\end{align*}
where $\tilde{\lambda}(\alpha):=\sum_{\nu=0}^{\alpha}\lambda(\nu)\gamma^{\alpha-\nu}/(\alpha-\nu)!$. 
Before attempting to evaluate $\left.\frac{\partial^n}{\partial b^n}\frac{1}{\Gamma(2k+b)}\right|_{b=1}$, we need to define one more object. Let
\begin{equation*}
\mathcal{Q}_{k}^{(\ell)}(\beta):=\frac{1}{\ell!}\frac{d^{\ell}}{d\beta^{\ell}}\frac{1}{(\beta)_k}.
\end{equation*}
Then it is known that \cite[Equation (27)]{greynat} $\mathcal{Q}_{0}^{(\ell)}(\beta)=\delta_{\ell,0}$ and for $k>0$ \cite[Equation (29)]{greynat},
\begin{align*}
\mathcal{Q}_{k}^{(\ell)}(\beta)=(-1)^{\ell}\sum_{j=0}^{k-1}\frac{(-1)^j}{j!(k-1-j)!(\beta+j)^{\ell+1}}.
\end{align*}
Then, $\left.\frac{\partial^n}{\partial b^n}\frac{1}{\Gamma(b)}\right|_{b=1}=n!\tilde{\lambda}(n)$, and by Leibniz rule, for any $k>0$,
\begin{align*}
\left.\frac{\partial^n}{\partial b^n}\frac{1}{\Gamma(2k+b)}\right|_{b=1}&=	\left.\frac{\partial^n}{\partial b^n}\frac{1}{(b)_{2k}\Gamma(b)}\right|_{b=1}\nonumber\\
&=\sum_{\ell=0}^{n}\binom{n}{\ell}\mathcal{Q}_{2k}^{(n-\ell)}(1)(n-\ell)!\ell!\tilde{\lambda}(\ell)\nonumber\\
&=n!(-1)^n\sum_{\nu=0}^{n}(-1)^{\nu}\lambda(\nu)\sum_{j=0}^{2k-1}\frac{(-1)^j}{j!(2k-1-j)!(1+j)^{n-\nu+1}}\sum_{\ell=0}^{n-\nu}\frac{(-\gamma(1+j))^\ell}{\ell!}\nonumber\\
&=\frac{n!(-1)^n}{(2k)!}\sum_{\nu=0}^{n}(-1)^{\nu}\lambda(\nu)\sum_{j=0}^{2k-1}\binom{2k}{j+1}\frac{(-1)^j}{(1+j)^{n-\nu}}\frac{e^{-\gamma(1+j)}\Gamma(1+n-\nu,-\gamma(1+j))}{(n-\nu)!}\nonumber\\
&=\frac{n!}{(2k)!}\sum_{\nu=0}^{n}\frac{(-1)^{\nu-1}\lambda(n-\nu)}{\nu!}\sum_{j=1}^{2k}\binom{2k}{j}\frac{(-e^{-\gamma})^j\Gamma(1+\nu,-\gamma j)}{j^{\nu}},
\end{align*}
where $\Gamma(a, z):=\int_{z}^{\infty}e^{-t}t^{a-1}\, dt$ is the incomplete gamma function. It looks unlikely, however, that the above double sum will simplify further. The matter is made more complicated by the fact that the coefficients $\lambda(n)$ defined in \eqref{lambda(n)} are quite involved and also that we further have an infinite sum over $k$ to consider; see the right-hand side of \eqref{ME another}. 

However, as we show, a completely different approach which begins with a result of Dzhrbashyan (see \eqref{dzhrbashyan} below) \emph{does} give us a nice explicit formula for $	\left.\frac{\partial^n}{\partial b^n}E_{2,b}(z)\right|_{b=1}$ in terms of well-known functions and the integral $\displaystyle\int_{0}^{\infty}\frac{u \cos(u)\log^{k}(u)}{u^2 +z}\, du$ which is one of the main objects investigated in this paper.

\begin{theorem}\label{Integ_relation}
	For $k\in\mathbb{N}\cup\{0\}$ and $z>0$,
	\begin{align}\label{Integ_relation_eqn}
		&\sum_{j=0}^{k}\binom{k}{j}\left(\frac{\pi}{2}\right)^j\cos\left(\frac{\pi j}{2}\right) \int_{0}^{\infty}\frac{u \sin(u) \log^{k-j}(u)}{u^2 +z}\, du \nonumber\\&=\frac{\pi}{2} \frac{\log^k(z)}{2^k} e^{-\sqrt{z}}+ \sum_{j=0}^{k}\binom{k}{j}\left(\frac{\pi}{2}\right)^j\sin\left(\frac{\pi j}{2}\right) \int_{0}^{\infty}\frac{u \cos(u) \log^{k-j}(u)}{u^2 +z}\, du.
	\end{align} 
\end{theorem}
\begin{proof}
For $-3<\textup{Re}(a)<1$ and $z>0$, we have \cite[p.~394, Formula \textbf{2.5.9.2}]{prudnikov1} 
	\begin{align}\label{sine wala}
		\int_{0}^{\infty} \frac{u^{1+a}\sin(u)}{u^2+z}\, du = \frac{1}{2\cos(\pi a/2)}\left\{-\pi z^{a/2} \sinh(\sqrt{z})+\Gamma(a)\sin(\pi a) {}_1F_{2}\left(1;\frac{1-a}{2},1-\frac{a}{2};\frac{z}{4}\right)\right\}.
	\end{align}
	Comparing \eqref{cos wala} with $w=\sqrt{z}$ and \eqref{sine wala}, we obtain
	\begin{align*}
		2\sin\left(\frac{\pi a}{2}\right) \int_{0}^{\infty}\frac{u^{1+a} \cos(u)}{u^2 +z}\, du + \pi z^{a/2}\cosh(\sqrt{z}) = 2\cos\left(\frac{\pi a}{2}\right) \int_{0}^{\infty}\frac{u^{1+a} \sin(u)}{u^2 +z}\, du + \pi z^{a/2}\sinh(\sqrt{z}).
	\end{align*}
	Now use the fact that $\sinh(x)-\cosh(x)=-e^{-x}$ to get, for $-2<\textup{Re}(a)<1$ and $z>0$,
	\begin{align}\label{tobedif}
		\sin\left(\frac{\pi a}{2}\right) \int_{0}^{\infty}\frac{u^{1+a} \cos(u)}{u^2 +z}\, du - \cos\left(\frac{\pi a}{2}\right) \int_{0}^{\infty}\frac{u^{1+a} \sin(u)}{u^2 +z}\, du = -\frac{\pi}{2}z^{a/2}e^{-\sqrt{z}}.
	\end{align}
	Differentiate \eqref{tobedif} $k$ times with respect to $a$ using Leibniz rule to get
	\begin{align*}
		&\sum_{j=0}^{k}\binom{k}{j}\left(\frac{\pi}{2}\right)^j\sin\left(\frac{\pi a}{2}+\frac{\pi j}{2}\right) \int_{0}^{\infty}\frac{u^{1+a} \cos(u) \log^{k-j}(u)}{u^2 +z}\, du \\\nonumber&- \sum_{j=0}^{k}\binom{k}{j}\left(\frac{\pi}{2}\right)^j\cos\left(\frac{\pi a}{2}+\frac{\pi j}{2}\right) \int_{0}^{\infty}\frac{u^{1+a} \sin(u) \log^{k-j}(u)}{u^2 +z}\, du = -\frac{\pi}{2} \frac{\log^k(z)}{2^k} z^{a/2} e^{-\sqrt{z}}.
	\end{align*}
Letting $a=0$, we obtain the desired result.	
\end{proof}
We are now ready to obtain the explicit representation of the coefficients in the Taylor series expansion of the Mittag-Leffler function $E_{2,b}(z)$ around $b=1$.
\begin{theorem}\label{MG_der}
	For $n\in\mathbb{N}\cup\{0\}$ and $z>0$,
	\begin{align}\label{MG_der_eqn}
		\left.\frac{\partial^n}{\partial b^n}E_{2,b}(z)\right|_{b=1}
		&=\cosh(\sqrt{z})\left(\frac{-\log(z)}{2}\right)^n \nonumber\\&\quad+ (-1)^n \sum_{k=0}^{n}\binom{n}{k}\left(\frac{\pi}{2}\right)^{k-1} \sin\left(\frac{k\pi}{2}\right)\int_{0}^{\infty}\frac{u \cos(u)}{u^2 +z}\log^{n-k}(u)\, du.
	\end{align}
\end{theorem}
\begin{proof}
	From \cite[p.~130]{dzhrbashyan}, for $0<\textup{Re}(b)<3$, and  $z>0$, Dzhrbashyan obtained a nice representation of the Mittag-Leffler function $E_{2, b}(z)$ defined in \eqref{2varmldef}. It is given by
	\begin{align}\label{dzhrbashyan}
		E_{2,b}(z)=\frac{1}{2}z^{\frac{1}{2}(1-b)}\left\{e^{\sqrt{z}}+e^{-i\pi(1-b)-\sqrt{z}}\right\}+\frac{\sin(\pi b)}{2\pi}\int_{0}^{\infty}\frac{e^{i\left(\sqrt{t}-\frac{\pi}{2}(1-b)\right)}}{t+z}t^{\frac{1}{2}(1-b)}\, dt.
	\end{align}
	In \cite[p.~1714--1716]{bdg_log}, it was proved that one can perform differentiation with respect to $b$ under the integral sign for the integral occurring in \eqref{dzhrbashyan}. The justification for taking successive derivatives under the integral sign can be similarly given.
	  
	Thus, we take the $n^{\textup{th}}$ derivative with respect to $b$ using Leibniz rule and then use binomial theorem to get
	\begin{align*}
		\frac{\partial^n}{\partial b^n}E_{2,b}(z) &= \frac{e^{\sqrt{z}}}{2}z^{\frac{1}{2}(1-b)}\left(\frac{-\log(z)}{2}\right)^n + \frac{e^{-\sqrt{z}}}{2} \sum_{k=0}^{n}\binom{n}{k}\left(\frac{-\log(z)}{2}\right)^k z^{\frac{1}{2}(1-b)}(i\pi)^{n-k}e^{-i\pi(1-b)} \\&\quad+\frac{1}{2 \pi}\sum_{k=0}^{n}\binom{n}{k}\pi^k\sin\left(\pi b+\frac{\pi k}{2}\right) \sum_{j=0}^{n-k}\binom{n-k}{j}\left(\frac{i\pi}{2}\right)^{n-k-j}e^{-i\frac{\pi}{2}(1-b)}\\&\quad\quad \times\int_{0}^{\infty}\frac{e^{i\sqrt{t}}}{t+z}\left(\frac{-\log(t)}{2}\right)^j t^{\frac{1}{2}(1-b)}\, dt \\&=\frac{e^{\sqrt{z}}}{2}z^{\frac{1}{2}(1-b)}\left(\frac{-\log(z)}{2}\right)^n + \frac{e^{-\sqrt{z}}}{2}z^{\frac{1}{2}(1-b)}e^{-i\pi(1-b)} \left(i\pi-\frac{\log(z)}{2}\right)^n \\&\quad+\frac{e^{-i\frac{\pi}{2}(1-b)}}{2 \pi}\sum_{k=0}^{n}\binom{n}{k}\pi^k\sin\left(\pi b+\frac{\pi k}{2}\right)\int_{0}^{\infty}\frac{e^{i\sqrt{t}}}{t+z}\left(\frac{i\pi}{2}-\frac{\log(t)}{2}\right)^{n-k} t^{\frac{1}{2}(1-b)}\, dt.
	\end{align*}
	Now let $b=1$ and employ change of variable $t=u^2$ in the integral on the right to obtain
	\begin{align*}
	\left.\frac{\partial^n}{\partial b^n}E_{2,b}(z)\right|_{b=1}
		&=\frac{e^{\sqrt{z}}}{2}\left(\frac{-\log(z)}{2}\right)^n + \frac{e^{-\sqrt{z}}}{2} \left(i\pi-\frac{\log(z)}{2}\right)^n \\&\quad-\frac{1}{\pi}\sum_{k=0}^{n}\binom{n}{k}\pi^k\sin\left(\frac{\pi k}{2}\right)\int_{0}^{\infty}\frac{u e^{iu}}{u^2+z}\left(\frac{i\pi}{2}-\log(u)\right)^{n-k}\, du.
	\end{align*}
The use of the fact $\sin\left(\frac{\pi k}{2}\right)=\frac{i^k-(-i)^k}{2i}$  and a repeated application of the binomial theorem yields
	\begin{align}\label{E2bk}
		\left.\frac{\partial^n}{\partial b^n}E_{2,b}(z)\right|_{b=1}
		&=\frac{e^{\sqrt{z}}}{2}\left(\frac{-\log(z)}{2}\right)^n + \frac{(-1)^ne^{-\sqrt{z}}}{2}\sum_{k=0}^{n}\binom{n}{k}(-i\pi)^{n-k}\frac{\log^k(z)}{2^k} \nonumber\\&\quad-\frac{1}{2 \pi i}\int_{0}^{\infty}\frac{u e^{iu}}{u^2+z}\left(\frac{3i\pi}{2}-\log(u)\right)^{n}\, du + \frac{1}{2 \pi i}\int_{0}^{\infty}\frac{u e^{iu}}{u^2+z}\left(\frac{-i\pi}{2}-\log(u)\right)^{n}\, du \nonumber\\&=\cosh(\sqrt{z})\left(\frac{-\log(z)}{2}\right)^n + \frac{(-1)^ne^{-\sqrt{z}}}{2}\sum_{k=0}^{n-1}\binom{n}{k}(-i\pi)^{n-k}\frac{\log^k(z)}{2^k} \nonumber\\&\quad-\frac{1}{2 \pi i}\int_{0}^{\infty}\frac{u e^{iu}}{u^2+z}\left(\frac{3i\pi}{2}-\log(u)\right)^{n}\, du + \frac{1}{2 \pi i}\int_{0}^{\infty}\frac{u e^{iu}}{u^2+z}\left(\frac{-i\pi}{2}-\log(u)\right)^{n}\, du,
	\end{align}
	where, in the last step, we separated  the $k=n$ term.
	
	Our goal is to now employ \eqref{Integ_relation_eqn} albeit in an equivalent form. To that end, simplify \eqref{Integ_relation_eqn}  using the facts $\sin\left(\frac{\pi j}{2}\right)=\frac{i^j-(-i)^j}{2i}$, $\cos\left(\frac{\pi j}{2}\right)=\frac{i^j+(-i)^j}{2}$ and the binomial theorem. This results in 
	\begin{align*}
		\frac{\pi}{2} \frac{\log^k(z)}{2^k} e^{-\sqrt{z}}&=\frac{1}{2}\int_{0}^{\infty}\frac{u \sin(u)}{u^2 +z}\left(\frac{i\pi}{2}+\log(u)\right)^k\, du+\frac{1}{2}\int_{0}^{\infty}\frac{u \sin(u)}{u^2 +z}\left(\frac{-i\pi}{2}+\log(u)\right)^k\, du \\&\quad-\frac{1}{2i}\int_{0}^{\infty}\frac{u \cos(u)}{u^2 +z}\left(\frac{i\pi}{2}+\log(u)\right)^k\, du+\frac{1}{2i}\int_{0}^{\infty}\frac{u \cos(u)}{u^2 +z}\left(\frac{-i\pi}{2}+\log(u)\right)^k\, du \\& =\frac{1}{2i}\int_{0}^{\infty}\frac{u e^{iu}}{u^2 +z}\left(\frac{-i\pi}{2}+\log(u)\right)^k\, du-\frac{1}{2i}\int_{0}^{\infty}\frac{u e^{-iu}}{u^2 +z}\left(\frac{i\pi}{2}+\log(u)\right)^k\, du.
	\end{align*}
	Therefore, the second expression on the right-hand side of \eqref{E2bk} becomes
	\begin{align*}
		\frac{(-1)^ne^{-\sqrt{z}}}{2} \sum_{k=0}^{n-1}\binom{n}{k}(-i\pi)^{n-k}\frac{\log^k(z)}{2^k} &= \frac{(-1)^n}{2\pi i}\sum_{k=0}^{n-1}\binom{n}{k}(-i\pi)^{n-k}\int_{0}^{\infty}\frac{u e^{iu}}{u^2 +z}\left(\frac{-i\pi}{2}+\log(u)\right)^k\, du \\&\quad- \frac{(-1)^n}{2\pi i}\sum_{k=0}^{n-1}\binom{n}{k}(-i\pi)^{n-k}\int_{0}^{\infty}\frac{u e^{-iu}}{u^2 +z}\left(\frac{i\pi}{2}+\log(u)\right)^k\, du.
	\end{align*}
	Add and subtract $k=n$ terms of both the finite sums on the right-hand side and again apply binomial theorem to get
	\begin{align*}
		&\frac{(-1)^ne^{-\sqrt{z}}}{2} \sum_{k=0}^{n-1}\binom{n}{k}(-i\pi)^{n-k}\frac{\log^k(z)}{2^k} \\&= \frac{(-1)^n}{2\pi i}\Bigg\{\int_{0}^{\infty}\frac{u e^{iu}}{u^2 +z}\left(\frac{-3i\pi}{2}+\log(u)\right)^n\, du - \int_{0}^{\infty}\frac{u e^{iu}}{u^2 +z}\left(\frac{-i\pi}{2}+\log(u)\right)^n\, du \\&\quad- \int_{0}^{\infty}\frac{u e^{-iu}}{u^2 +z}\left(\frac{-i\pi}{2}+\log(u)\right)^k\, du + \int_{0}^{\infty}\frac{u e^{-iu}}{u^2 +z}\left(\frac{i\pi}{2}+\log(u)\right)^n\, du\Bigg\}.
	\end{align*}
	Substituting the above expression in \eqref{E2bk} and simplifying, we see that
	\begin{align*}
		\left.\frac{\partial^n}{\partial b^n}E_{2,b}(z)\right|_{b=1}
		&=\cosh(\sqrt{z})\left(\frac{-\log(z)}{2}\right)^n + \frac{(-1)^n}{\pi i} \Bigg\{-\int_{0}^{\infty}\frac{u \cos(u)}{u^2 +z}\left(\frac{-i\pi}{2}+\log(u)\right)^n\, du \\&\quad + \int_{0}^{\infty}\frac{u \cos(u)}{u^2 +z}\left(\frac{i\pi}{2}+\log(u)\right)^n\, du\Bigg\}.
	\end{align*}
 Applying the binomial theorem two more times, we are led to
	\begin{align*}
		\left.\frac{\partial^n}{\partial b^n}E_{2,b}(z)\right|_{b=1}
		&=\cosh(\sqrt{z})\left(\frac{-\log(z)}{2}\right)^n \\&\quad+ \frac{(-1)^n}{\pi i}\sum_{k=0}^{n}\binom{n}{k} \bigg\{\left(\frac{i\pi}{2}\right)^k-\left(\frac{-i\pi}{2}\right)^k\bigg\}\int_{0}^{\infty}\frac{u \cos(u)}{u^2 +z}\log^{n-k}(u)\, du,
	\end{align*}
	which is nothing but \eqref{MG_der_eqn}.
\end{proof}

\begin{corollary}
Theorem \ref{psml} holds true.
\end{corollary}
\begin{proof}
It follows trivially from Theorem \ref{MG_der}.
\end{proof}
In what follows, we give an almost closed-form evaluation of an exotic infinite series. We begin with a lemma whose $j=0$ case appears in \cite[Equation (3.11)]{dixitlap}.
\begin{lemma}\label{psi j addition}
Let $\textup{Re}(w)>0$ and $j\in\mathbb{N}\cup\{0\}$. Then
\small\begin{align}\label{gen dixitlap}
\psi_j(iw)+\psi_j(-iw)=-\frac{1}{iw}\left(\log^j(iw)-\log^j(-iw)\right)+\lim_{N\to\infty}\left[\frac{2\log^{j+1}(N+1)}{j+1}-\sum_{\ell=1}^{N}\left(\frac{\log^j(\ell+iw)}{\ell+iw}+\frac{\log^j(\ell-iw)}{\ell-iw}\right)\right].
\end{align}
\end{lemma}
\normalsize
\begin{proof}
	Using \eqref{scz} with $w=1$ in \eqref{psikz}  we see that
	\begin{align*}
\psi_j(iw)+\psi_j(-iw)&=	-\frac{1}{iw}\left(\log^j(iw)-\log^j(-iw)\right)-\lim_{N\to\infty}\Bigg[2\sum_{\ell=0}^{N}\frac{\log^j(\ell+1)}{\ell+1}-\frac{2\log^{j+1}(N+1)}{j+1}\nonumber\\
	&\quad+\sum_{\ell=1}^{N}\left(\frac{\log^j(\ell+iw)}{\ell+iw}-\frac{\log^j(\ell)}{\ell}\right)+\sum_{\ell=1}^{N}\left(\frac{\log^j(\ell-iw)}{\ell-iw}-\frac{\log^j(\ell)}{\ell}\right)\Bigg]\nonumber\\
	&=-\frac{1}{iw}\left(\log^j(iw)-\log^j(-iw)\right)-\lim_{N\to\infty}\Bigg[\frac{2\log^{j}(N+1)}{N+1}-\frac{2\log^{j+1}(N+1)}{j+1}\nonumber\\
	&\quad+\sum_{\ell=1}^{N}\left(\frac{\log^j(\ell+iw)}{\ell+iw}+\frac{\log^j(\ell-iw)}{\ell-iw}\right)\Bigg],
	\end{align*}
	which results in \eqref{gen dixitlap}, since $\lim_{N\to\infty}\log^{j}(N+1)/(N+1)=0$.

\end{proof}
\begin{corollary}\label{MG_der cor}
Let $b_{k,j}$ be defined in \eqref{bkj}. For $n\in\mathbb{N}\cup\{0\}$,
	\begin{align}\label{Bj-1}
	&\sum_{m=1}^{\infty}\left\{	\left.\frac{\partial^n}{\partial b^n}E_{2,b}(4\pi^2m^2)\right|_{b=1}-(-\log(2\pi m))^n\cosh(2\pi m)\right\}\nonumber\\
	&=\frac{(-1)^n}{4}\left(\frac{\pi}{2}\right)^{n-1}\sum_{k=0}^{n}\binom{n}{k}\sin\left(\frac{(n-k)\pi}{2}\right)\left(\frac{2}{\pi}\right)^k
\sum_{j=0}^{k}(-1)^{j-1}b_{k+1,j}\left\{\left(\frac{\pi}{2}\right)^j\sin\left(\frac{\pi j}{2}\right)\left(\frac{\pi}{j+1}-1\right)+L_j\right\},
	\end{align}
where
\begin{equation}\label{lj limit}
L_j:=\lim_{N\to\infty}\left\{\frac{2}{j+1}\log^{j+1}(N+1)-\sum_{\ell=1}^{N}\left(\frac{\log^j(\ell+i)}{\ell+i}+\frac{\log^j(\ell-i)}{\ell-i}\right)\right\}.
\end{equation}
\end{corollary}
\begin{proof}
Let $z=4\pi^2 m^2$, $m\in\mathbb{N}$, in Theorem \ref{MG_der}, subtract $(-\log(2\pi m)^n\cosh(2\pi m)$ from both sides, replace $k$ by $n-k$ on the right-hand side, and then sum each of the resulting two sides from $m=1$ to $\infty$ so as to have
\begin{align}\label{Bj0}
&\sum_{m=1}^{\infty}\left\{	\left.\frac{\partial^n}{\partial b^n}E_{2,b}(4\pi^2m^2)\right|_{b=1}-(-\log(2\pi m))^n\cosh(2\pi m)\right\}\nonumber\\
&=(-1)^n\left(\frac{\pi}{2}\right)^{n-1} \sum_{k=0}^{n}\binom{n}{k}\left(\frac{2}{\pi}\right)^{k} \sin\left(\frac{(n-k)\pi}{2}\right)\sum_{m=1}^{\infty}\int_{0}^{\infty}\frac{u \cos(u)}{u^2 +4\pi^2m^2}\log^{k}(u)\, du\nonumber\\
&=\frac{(-1)^n}{4}\left(\frac{\pi}{2}\right)^{n-1} \sum_{k=0}^{n}\binom{n}{k}\left(\frac{2}{\pi}\right)^{k} \sin\left(\frac{(n-k)\pi}{2}\right)\sum_{j=0}^{k} (-1)^{j-1} b_{k+1,j}\,\mathscr{B}_{j}(1),
\end{align} 
where, in the last step, we invoked Theorem \ref{Gen3.4} with $w=1$. We now simplify $\mathscr{B}_{j}(1)$. To that end, invoking Lemma \ref{psi j addition} with $w=1$ and substituting it in the definition of $\mathscr{B}_{j}(w)$ with $w=1$, we have
\begin{align}\label{Bj1}
\mathscr{B}_j(1) &:= -\frac{\log^{j+1}(i)}{j+1}-\frac{\log^{j+1}(-i)}{j+1}+\frac{\log^{j}(i)}{2i}-\frac{\log^{j}(-i)}{2i}+\psi_{j}(i)+\psi_{j}(-i)\nonumber\\
&=\frac{-2}{j+1}\left(\frac{\pi}{2}\right)^{j+1}\cos\left(\frac{\pi}{2}(j+1)\right)+\left(\frac{\pi}{2}\right)^{j}\sin\left(\frac{\pi j}{2}\right)-\frac{1}{i}\left(\log^j(i)-\log^j(-i)\right)\nonumber\\
&\quad+\lim_{N\to\infty}\left[\frac{2\log^{j+1}(N+1)}{j+1}-\sum_{\ell=1}^{N}\left(\frac{\log^j(\ell+i)}{\ell+i}+\frac{\log^j(\ell-i)}{\ell-i}\right)\right]\nonumber\\
&=\left(\frac{\pi}{2}\right)^j\sin\left(\frac{\pi j}{2}\right)\left(\frac{\pi}{j+1}-1\right)+L_j,
\end{align}
where $L_j$ is defined in \eqref{lj limit}. Substituting \eqref{Bj1} in \eqref{Bj0} yields \eqref{Bj-1}.
\end{proof}
\begin{remark}
The special case $n=1$ of the above corollary is the special case $u=2\pi$ of \cite[Theorem 3.5]{DGKM}, namely,
\begin{equation*}
	\sum_{m=1}^{\infty}\sum_{k=0}^{\infty}\frac{(mu)^{2k}}{(2k)!}\left(\psi(2k+1)-\log(mu)\right)=\frac{1}{2}\left\{\log\left(\frac{u}{2\pi}\right)-\frac{1}{2}\left(\psi\left(\frac{iu}{2\pi}\right)+\psi\left(\frac{-iu}{2\pi}\right)\right)\right\},
\end{equation*}
which is easy to derive once we observe 
$L_0=-\frac{1}{2}\left(\psi(i)+\psi(-i)\right)$ using the $w=1$ and $j=0$ case of Lemma \ref{psi j addition}.
\end{remark}
\section{Concluding Remarks}\label{cr}

We conclude the paper with a few problems and questions.
\begin{enumerate}
\item This paper contains a number of results where a blind interchange between summation, integration, differentiation and/or limiting operations yields divergent expressions or an incorrect result. One such case is Corollary \ref{ldsi}. We gave an indirect proof of it which involves Theorem 1.7 from \cite{AK}, that is, \eqref{Thm 1.7 CA}. This identity requires quite a few results for its derivation, for example, Guinand's generalization of the Poisson summation formula.  It would be nice to obtain a direct proof of Corollary \ref{ldsi}. Also, it seems that the result is valid not just for $w>0$ but for Re$(w)>0$ as well.

\item For a fixed $z$, now that the Taylor coefficients $a_n(z)$ of the entire function $E_{2,b}(z)$ in variable $b$ are explicitly known (see \eqref{MG_der_eqn1}),it would be nice to find its order. Note that for a fixed $a$ with Re$(a)>0$ and fixed $b$, the order of $E_{a,b}(z)$, as a function of the variable $z$, is known to be $1/\textup{Re}(a)$  \cite[p.~56]{gkmr}.

\end{enumerate}
\begin{center}
\textbf{Acknowledgements}
\end{center}
The authors thank Professor Viacheslav V. Saenko for helpful discussion on Mittag-Leffler functions. The second author's research is funded by the Swarnajayanti Fellowship grant SB/SJF/2021-22/08 (Govt. of India) and by the N Rama Rao chair professorship at IIT Gandhinagar. The first author was a postdoctoral fellow at IIT Gandhinagar funded by the grant SB/SJF/2021-22/08. 

\begin{center}
\textbf{AI declaration}
\end{center}
No artificial intelligence tools were used in this paper. It is solely the work of the authors.

\end{document}